\documentclass[12pt,a4paper]{article}

\usepackage[
tmargin=3.2cm,
bmargin=3.2cm,
lmargin=2.2cm,
rmargin=2.2cm
]{geometry}

\usepackage{amsmath,amssymb}
\usepackage{amsthm}
\usepackage{enumerate}
\usepackage{authblk}
\usepackage{placeins}
\usepackage{lineno}

\theoremstyle{plain}
\newtheorem{theorem}{Theorem}[section]
\newtheorem{lemma}[theorem]{Lemma}

\newtheorem{problem}[theorem]{Problem}

\theoremstyle{definition}
\newtheorem{definition}[theorem]{Definition}
\theoremstyle{remark}
\newtheorem{remark}[theorem]{Remark}

\DeclareMathOperator{\supp}{supp}
\DeclareMathOperator{\Supp}{Supp}
\DeclareMathOperator{\fix}{fix}
\DeclareMathOperator{\sgn}{sgn}
\DeclareMathOperator{\Tr}{Tr}

\usepackage[bookmarks=false,colorlinks=true,linkcolor=blue,citecolor=blue,urlcolor=blue,hyperfootnotes=false]{hyperref}
\hypersetup{
  pdftitle={The Aldous property for normal Cayley graphs on symmetric groups defined by support sizes},
  pdfauthor={Chenhui Lv and Sanming Zhou}
}

\usepackage{xcolor}
\usepackage[normalem]{ulem}

\title{The Aldous property for normal Cayley graphs on symmetric groups defined by support sizes}

\author[1]{Chenhui Lv\thanks{Corresponding author.}}
\author[2]{Sanming Zhou}

\affil[1]{\small
School of Mathematical Sciences,
University of Science and Technology of China,
Hefei 230026, People's Republic of China}

\affil[2]{\small
School of Mathematics and Statistics,
The University of Melbourne,
Parkville, VIC 3010, Australia}

\affil[ ]{\small
E-mail addresses:
\texttt{lch1994@mail.ustc.edu.cn} (Chenhui Lv),
\texttt{sanming@unimelb.edu.au} (Sanming Zhou)}

\date{\today}

\begin{document}
	
\openup 0.5\jot
	
\maketitle

\begin{abstract}
For $I\subseteq\{2,3,\ldots,n\}$, let $\Supp_n(I)$ denote the set of permutations in $S_n$ whose support sizes belong to $I$. We study the second largest eigenvalue $\Lambda(I)$ of the normal Cayley graph $\mathrm{Cay}(S_n,\Supp_n(I))$ for $n-1\in I\subseteq\{2,3,\ldots,n-1\}$. We prove that, for all sufficiently large $n$, $\Lambda(I)$ is only attained by one or both of the irreducible representations $\rho_{(n-1,1)}$ and $\rho_{(n-3,3)}$. Let $t_n$ be the unique integer satisfying $(t_n-1)!\le n(n-5)/2<t_n!$, and set $M(I)=\max(I\setminus\{n-1\})$ when $I\ne\{n-1\}$. If $I=\{n-1\}$ or $M(I)\le n-t_n-1$, then $\Lambda(I)$ is attained uniquely by $\rho_{(n-3,3)}$. If $M(I)\ge n-t_n+1$, then $\Lambda(I)$ is attained by $\rho_{(n-1,1)}$ and the graph has the Aldous property. 
In the critical case $M(I)=n-t_n$, we determine when $\Lambda(I)$ is attained by $\rho_{(n-1,1)}$ or $\rho_{(n-3,3)}$ in two subcases, and prove in the remaining subcase that it transits from $\rho_{(n-3,3)}$ to $\rho_{(n-1,1)}$ exactly once along a linear order on the subsets $I$.
\end{abstract}


\section{Introduction}

All graphs considered in this paper are finite and undirected with no loops or parallel edges. The \emph{eigenvalues} of a graph $\Gamma$ are the eigenvalues of its adjacency matrix, arranged in
non-increasing order
$\lambda_1(\Gamma)\ge\lambda_2(\Gamma)\ge\cdots$, and the \emph{spectrum} of $\Gamma$ is the set of its eigenvalues together with their multiplicities. The difference $\lambda_1(\Gamma) - \lambda_2(\Gamma)$ is called the \emph{spectral gap} of $\Gamma$. 
If the largest eigenvalue has multiplicity $t$, then
$\lambda_{t+1}(\Gamma)$ is called the \emph{strictly second largest
eigenvalue} of $\Gamma$. For a matrix $M$ with real eigenvalues,
$\lambda_1(M)$ denotes its largest eigenvalue.

Let $G$ be a finite group with identity element $e$, and let
$S\subseteq G\setminus\{e\}$ be inverse-closed. The
\emph{Cayley graph} of $G$ with connection set $S$, denoted by
$\mathrm{Cay}(G,S)$, is the graph with vertex set $G$ and edge set
$\bigl\{\{g,gs\}:g\in G,\ s\in S\bigr\}$.
This graph is $|S|$-regular with $[G:\langle S\rangle]$ connected components, where $\langle S\rangle$ denotes the subgroup of $G$ generated by $S$.
In particular, $\mathrm{Cay}(G,S)$ is connected if and only if
$\langle S\rangle=G$. We say that $\mathrm{Cay}(G,S)$ is a
\emph{normal Cayley graph} if $S$ is closed under conjugation in $G$,
equivalently, if $S$ is the union of some conjugacy classes of $G$.

For a graph $\Gamma$ with vertex set
$[n]:=\{1,2,\ldots,n\}$, let
$T(\Gamma):=\{(i\,j)\in S_n:\{i,j\}\in E(\Gamma)\}$, where $S_n$ is the symmetric group on $[n]$.
If $\Gamma$ is connected, then so is
$\mathrm{Cay}(S_n,T(\Gamma))$.
Aldous' spectral gap conjecture~\cite{AldousWEB}
implies that any connected graph $\Gamma$ and its
associated Cayley graph $\mathrm{Cay}(S_n,T(\Gamma))$
have the same second smallest Laplacian eigenvalue.
Equivalently, the continuous-time random walk on
$\Gamma$ and the corresponding interchange process
have the same spectral gap.
This conjecture was established for several special
classes of graphs~\cite{C2010JAC,DS1981ZWVG,FOW1985AP}
before being proved in full by Caputo, Liggett and
Richthammer~\cite{CLR2010JAMS} in 2010.
Their result also covers the more general weighted
case; see \cite[Section~8.1]{LZ2022EJC} for further
background. Throughout this paper, we consider
only the unweighted case.

Aldous' spectral gap conjecture also admits a
representation-theoretic formulation. Let $G$ be a
finite group, and let
$\widehat{G}=\{\rho_1,\ldots,\rho_k\}$
be a complete set of pairwise inequivalent complex
irreducible representations of $G$, with $\rho_1$
being the trivial representation. For each $i$,
write $d_i=\dim\rho_i$, and let $\chi_i$ and
$\tilde{\chi}_i=\chi_i/d_i$ denote the character
and normalized character of $\rho_i$, respectively.
Let $S\subseteq G\setminus\{e\}$ be inverse-closed,
where $e$ is the identity of $G$, and put
$\rho_i(S)=\sum_{s\in S}\rho_i(s)$.
The adjacency matrix of $\mathrm{Cay}(G,S)$ is
$\sum_{s\in S}R_{\mathrm{reg}}(s)$, where
$R_{\mathrm{reg}}$ is the right regular representation
of $G$~\cite{KS2011OUP}. 
By the decomposition of
the regular representation, $\sum_{s\in S}R_{\mathrm{reg}}(s)$ is similar to
$d_1\rho_1(S)\oplus d_2\rho_2(S)\oplus \cdots\oplus d_k\rho_k(S)$,
where $d_i\rho_i(S)$ denotes the direct sum of $d_i$ copies
of $\rho_i(S)$ (see \cite[Proposition~7.1]{KS2011OUP}).
Thus the spectrum of $\mathrm{Cay}(G,S)$ is the
multiset union of the spectra of $\rho_i(S)$,
each repeated $d_i$ times. Following
\cite{LXZ2023EJC}, an eigenvalue $\mu$ of
$\mathrm{Cay}(G,S)$ is said to be
\emph{attained by} $\rho_i$ if
$\mu=\lambda_1(\rho_i(S))$.
Since $\mathrm{Cay}(G,S)$ has
$t=[G:\langle S\rangle]$ connected components,
its strictly second largest eigenvalue is
$\lambda_{t+1}(\mathrm{Cay}(G,S))$; this eigenvalue is attained
by $\rho_i$ precisely when
$\lambda_{t+1}(\mathrm{Cay}(G,S))
=\lambda_1(\rho_i(S))$.
If $\mathrm{Cay}(G,S)$ is normal, then Schur's lemma implies that each
$\rho_i(S)$ is a scalar matrix, and the eigenvalues of
$\mathrm{Cay}(G,S)$ are given by
(\cite{DS1981ZWVG,Z1988JA})
\begin{equation}
\label{eq:muj}
\mu_j=\frac{1}{\chi_j(e)}\sum_{s\in S}\chi_j(s)=\sum_{s\in S}\tilde{\chi}_j(s),\quad j=1,2,\ldots,k.
\end{equation}
Moreover, the multiplicity of $\mu_j$ is equal to
$\sum_{1\leq i\leq k,\, \mu_i=\mu_j}\chi_i(e)^2$. Thus, if
$\mathrm{Cay}(G,S)$ is normal, then an eigenvalue $\mu$ of
$\mathrm{Cay}(G,S)$ is attained by $\rho_i$ if and only if
$\mu = \sum_{s\in S} \tilde{\chi}_i(s)$, and in particular the
strictly second largest eigenvalue of $\mathrm{Cay}(G,S)$ is
attained by $\rho_i$ if and only if
$\lambda_{t+1}(\mathrm{Cay}(G,S))=\sum_{s\in S}
\tilde{\chi}_i(s)$.

A \emph{partition} of $n$ is a sequence
$\gamma=(\gamma_1,\gamma_2,\ldots,\gamma_m)$ of positive integers such that
$\gamma_1\ge\gamma_2\ge\cdots\ge\gamma_m$ and
$\gamma_1+\cdots+\gamma_m=n$.
The irreducible complex representations of $S_n$ are
indexed by partitions of $n$ via Specht modules
\cite{S2001SPR}. 
For a partition $\zeta$ of $n$, written
$\zeta\vdash n$, let $\rho_\zeta$ be the corresponding
irreducible representation, with character $\chi_\zeta$
and normalized character $\tilde{\chi}_\zeta$.
In particular, $\rho_{(n-1,1)}$, $\rho_{(1^n)}$ and $\rho_{(n)}$ are the \emph{standard}, \emph{sign} and \emph{trivial} representations of $S_n$, respectively.
As observed in \cite{C2010JAC,C2016CA,PP2020TAMS},
Aldous' spectral gap conjecture is equivalent to
the assertion that, for every connected graph
$\Gamma$ on $[n]$, the second largest eigenvalue
of $\mathrm{Cay}(S_n,T(\Gamma))$ is attained by
$\rho_{(n-1,1)}$, that is,
$\lambda_2(\mathrm{Cay}(S_n,T(\Gamma)))
=\lambda_1(\rho_{(n-1,1)}(T(\Gamma)))$.
This representation-theoretic formulation
motivates the following generalization of
Aldous' spectral gap conjecture; see
\cite{AKP2025MPCPS,C2020LAA,K2011GGD,PP2020TAMS}
for other generalizations.

\begin{definition}[{\cite[Definition~1.1]{LXZ2023EJC}}]
\label{Def:Aldous-property}
A Cayley graph $\mathrm{Cay}(S_n,S)$ of $S_n$ is said to have the
\emph{Aldous property} if its strictly second largest eigenvalue
is attained by the standard representation of $S_n$, that is,
$\lambda_{t+1}(\mathrm{Cay}(S_n,S))=\lambda_1(\rho_{(n-1,1)}(S))$,
where $t=[S_n:\langle S\rangle]$.
\end{definition}

In particular, if $\mathrm{Cay}(S_n, S)$ is normal, then it has the Aldous property if and only if $\lambda_{t+1}(\mathrm{Cay}(S_n, S)) = \sum_{\sigma \in S} \tilde{\chi}_{(n-1,1)}(\sigma)$.

For results on the Aldous property for normal Cayley graphs, see, for example,
\cite{DS1981ZWVG,HH2019JAC,HHC2019EJC,LXZ2023EJC,LXZ2024JCTA,LZ2026ARXIV,MR2023BMMSS,PP2020TAMS}.
For results on the Aldous property for nonnormal Cayley graphs, see, for example,
\cite{C2009EJC,CT2017EJC,FOW1985AP,GZ2026ARXIV,HH2019JAC,LXZ2026JCTA,SZ2022JAC}.
For a broader account of results on the second largest eigenvalue of Cayley graphs,
see \cite[Section~8]{LZ2022EJC}.

For $\sigma\in S_n$, define
$\supp(\sigma):=\{i\in[n]:\sigma(i)\ne i\}$ and
$\fix(\sigma):=\{i\in[n]:\sigma(i)=i\}$. Thus
$|\supp(\sigma)|+|\fix(\sigma)|=n$.
For a set $I\subseteq\{2,3,\ldots,n\}$, define
\[
\Supp_n(I):=\{\sigma\in S_n:|\supp(\sigma)|\in I\}.
\]
When
$I=\{k\}$, we write
\[
\Supp_n(k):=\{\sigma\in S_n:|\supp(\sigma)|=k\}.
\]
Since support size is invariant under conjugation and inversion,
$\Supp_n(I)$ is inverse-closed and is a union of conjugacy classes
of $S_n$. Consequently, $\mathrm{Cay}(S_n,\Supp_n(I))$ is a normal
Cayley graph. For $0\le k\le n-2$, the graph
$\mathrm{Cay}(S_n,\Supp_n(n-k))$ is the $k$-point fixing graph
studied by Ku, Lau and Wong~\cite{KLW2015LAA}, who derived a recurrence for
its eigenvalues. Ebrahimi~\cite{E2026JAC} recently obtained an
explicit hook formula for the eigenvalues of these graphs.

Li, Xia and Zhou~\cite[Theorem~1.3]{LXZ2023EJC}
proved that, for all sufficiently large $n$ and every
nonempty proper subset $I\subsetneq\{2,3,\ldots,n\}$
satisfying $|I\cap\{n-1,n\}|\ne1$, $\mathrm{Cay}(S_n,\Supp_n(I))$ has the Aldous
property if and only if $I\cap\{n-1,n\}=\emptyset$.
They further proposed the following problems
\cite[Problems~1.1 and~1.2]{LXZ2023EJC}. 

\begin{problem}\label{Prob:problem-1}
Give a necessary and sufficient condition for
$\mathrm{Cay}(S_n,\Supp_n(I))$ with
$\{n-1\}\subsetneq I\subsetneq\{2,3,\ldots,n-2,n-1\}$ to have the
Aldous property for sufficiently large $n$.
\end{problem}

\begin{problem}\label{Prob:problem-2}
Give a necessary and sufficient condition for
$\mathrm{Cay}(S_n,\Supp_n(I))$ with
$\{n\}\subsetneq I\subseteq\{2,3,\ldots,n-2,n\}$ to have the Aldous
property for sufficiently large $n$.
\end{problem}

Lv and Zhou~\cite{LZ2026ARXIV} solved Problem~\ref{Prob:problem-2}. For sufficiently large $n$, they showed that the graphs in question do not have the Aldous property and that their strictly second largest eigenvalue is attained by $\rho_{(n-2,2)}$.

In this paper, we study Problem~\ref{Prob:problem-1}, where we allow $I = \{n-1\}$ or $I=\{2,3,\ldots,n-1\}$. In this case, $\langle\Supp_n(I)\rangle$ is a nontrivial normal subgroup of $S_n$ since $\Supp_n(I)$ is closed under conjugation and contains $\Supp_n(n-1)$. Moreover, $\langle\Supp_n(I)\rangle$ cannot be contained in $A_n$ as it contains an odd permutation. Therefore, if $n \ge 5$ and $\{n-1\}\subseteq I\subseteq\{2,3,\ldots,n-2,n-1\}$, then $\langle\Supp_n(I)\rangle = S_n$, so $\mathrm{Cay}(S_n,\Supp_n(I))$ is connected, and hence its strictly second largest eigenvalue is simply its second largest eigenvalue. For sufficiently large $n$, we show that the second largest eigenvalue of $\mathrm{Cay}(S_n,\Supp_n(I))$ is attained by at least one of $\rho_{(n-1,1)}$ and $\rho_{(n-3,3)}$, and that the Aldous property is governed by sharp threshold conditions, with a single transition along a linear order in the intermediate case.

Consider sets $I$ such that $n-1\in I\subseteq\{2,3,\ldots,n-1\}$. If 
$I \neq \{n-1\}$, set
$$
M(I):=\max\bigl(I\setminus\{n-1\}\bigr). 
$$ 
If $n\ge6$, let $t_n$ be the unique positive integer satisfying 
$$
(t_n-1)!\le \frac{n(n-5)}{2}<t_n!.
$$ 
Let 
\begin{equation}
\label{eq:calFn}
\mathcal F_n = \{I: n-1\in I\subseteq\{2,3,\ldots,n-1\},\ M(I)=n-t_n\}. 
\end{equation}
For $I\in\mathcal F_n$ and $t_n+1\le i\le n-2$, let
\begin{equation}
\label{eq:eps}
\varepsilon_i(I)= \begin{cases}
1, & \text{ if } n-i\in I \\
0, & \text{ if } n-i\notin I.
\end{cases}
\end{equation}
The natural lexicographic order on $\{(\varepsilon_{t_n+1}(I),\ldots,\varepsilon_{n-2}(I)): I\in\mathcal F_n\}$ induces a linear order $<_{\rm lex}$ on $\mathcal F_n$; that is, for distinct $I, J \in\mathcal F_n$, $I<_{\rm lex} J$ if and only if
$\varepsilon_{i_0}(I) < \varepsilon_{i_0}(J)$, where $i_0$ is the smallest  $i\in\{t_n+1,\ldots,n-2\}$ such that $\varepsilon_i(I)\ne\varepsilon_i(J)$. It is readily seen that the least and greatest elements of $\mathcal F_n$ under $<_{\rm lex}$ are, respectively, 
$$
I_{\min}:=\{n-t_n,n-1\}\ \text{ and }\
I_{\max}:=\{2,3,\ldots,n-t_n,n-1\}.
$$ 
Set 
\begin{equation}
	\label{eq:qx}
	q(x):=x^3-6x^2+8x-1.
\end{equation}

The main result in this paper is as follows. 

\begin{theorem}\label{Thm:main-aldous-threshold}
There exists a positive integer $N_1$, independent of the choice of $I$,
such that, for every $n\ge N_1$ and every set $I$ with
$n-1\in I\subseteq\{2,3,\ldots,n-1\}$, the second largest eigenvalue $\Lambda(I)$ of $\mathrm{Cay}(S_n,\Supp_n(I))$ is only attained by one or both of
$\rho_{(n-1,1)}$ and $\rho_{(n-3,3)}$. Moreover, for $I=\{n-1\}$, $\Lambda(I)$ is attained uniquely by $\rho_{(n-3,3)}$; for $I\ne\{n-1\}$, the following statements hold:
\begin{enumerate}[\rm(a)]
\item if $M(I)\ge n-t_n+1$, then
$\Lambda(I)$ is attained uniquely by $\rho_{(n-1,1)}$;

\item if $M(I)\le n-t_n-1$, then 
$\Lambda(I)$ is attained uniquely by $\rho_{(n-3,3)}$;

\item if $M(I)=n-t_n$, then
\begin{enumerate}[\rm(i)]
\item $\Lambda(I)$ is attained uniquely by $\rho_{(n-3,3)}$ provided that $n(n-5)-2(t_n-1)!\le t_n^2-5t_n+5$;

\item $\Lambda(I)$ is attained uniquely by $\rho_{(n-1,1)}$ provided that $n(n-5)-2(t_n-1)!\ge \frac{2(t_n-1)!+q(t_n)}{t_n-1}$;

\item $\lambda_{(n-1,1)}(\Supp_n(I))-
\lambda_{(n-3,3)}(\Supp_n(I))$ is strictly increasing on $\mathcal F_n$ with respect to the linear order $<_{\rm lex}$ provided that $t_n^2-5t_n+5<n(n-5)-2(t_n-1)!
<\frac{2(t_n-1)!+q(t_n)}{t_n-1}$, and this difference is negative when $I = I_{\min}$ and positive when $I = I_{\max}$.
\end{enumerate}
\end{enumerate}
In particular, in cases (a) and (c)(ii), $\mathrm{Cay}(S_n,\Supp_n(I))$ has the Aldous property, and in cases (b) and (c)(i), $\mathrm{Cay}(S_n,\Supp_n(I))$ does not have the Aldous property.
\end{theorem}

\begin{remark}\label{Rem:critical-lex-transition}
In case (c)(iii) of Theorem~\ref{Thm:main-aldous-threshold}, the $\Lambda(I)$-attaining representation changes exactly once along $<_{\rm lex}$, from $\rho_{(n-3,3)}$ to
$\rho_{(n-1,1)}$, with at most one set $I$ at which the two eigenvalues
are equal. Unfortunately, we are unable to determine the explicit location of this transition.
\end{remark}

The rest of this paper is organized as follows.
Section~\ref{Sec:preliminaries} introduces the notation for partitions and characters and presents some preliminary results, including ten exact eigenvalue formulas.
Section~\ref{Sec:intermediate-support} proves
$\lambda_{(n-3,3)}(\Supp_n(k)) > \lambda_\zeta(\Supp_n(k))$
for $4\le k\le n-6$ and partitions $\zeta\ne(n-3,3)$ having at least three boxes outside each of the first row and first column, provided that $n$ is sufficiently large (see Theorem  \ref{Thm:n33-intermediate-support-domination}).
Section~\ref{Sec:remaining-support} handles $k\in\{2,3,n-5,\ldots,n-1\}$ and proves the corresponding inequality with $\Supp_n(k)$ replaced by $\Supp_n(I)$ for $n-1\in I\subseteq\{2,3,\ldots,n-1\}$ and partitions $\zeta$ having at least four boxes outside each of the first row and first column, provided that $n$ is sufficiently large (see Theorem \ref{Thm:n33-full-support-domination}).
Section~\ref{Sec:remaining-partitions} treats partitions with at most three boxes outside the first row or first column and proves that the second largest eigenvalue of $\mathrm{Cay}(S_n,\Supp_n(I))$ is attained by $\rho_{(n-1,1)}$ or $\rho_{(n-3,3)}$. Using this we then prove that the same result is true for all partitions of $n$ (see Theorem \ref{Cor:aldous-two-candidate}).
Section~\ref{Sec:final-comparison} compares these two eigenvalues and completes the proof of Theorem~\ref{Thm:main-aldous-threshold}.
Finally, Section~\ref{Sec:conclusion} discusses the consequences for the Aldous property and proposes two open problems.

\section{Preliminaries}\label{Sec:preliminaries}

The reader is referred to \cite{J1978SPR,JK1981AW,S2001SPR} for the representation-theoretic definitions used in this paper. The \emph{Young diagram} of a partition $\gamma\vdash n$ is the left-justified array of boxes with
$\gamma_i$ boxes in row $i$. We index the boxes by pairs $(i,j)$,
where $i$ is the row number counted from top to bottom and $j$ is the
column number counted from left to right. A box is called
\emph{removable} if deleting it leaves the Young diagram of a
partition.
We identify partitions with their Young diagrams throughout.
Every permutation $\sigma\in S_n$ decomposes into disjoint cycles.
Its \emph{cycle type} is the partition of $n$ whose parts are the
cycle lengths. Two elements of $S_n$ are conjugate if and only if they have the same
cycle type. Thus the conjugacy classes correspond to partitions of
$n$.
For $i\ge1$, let $c_i(\sigma)$ be the number of
$i$-cycles of $\sigma$.
In particular, $c_1(\sigma)=|\fix(\sigma)|$ is the number of fixed points of $\sigma$. 
For $\gamma\vdash n$, let $c_i(\gamma)$ denote the number of
parts of $\gamma$ equal to $i$; this is also the number of $i$-cycles
of a permutation of cycle type $\gamma$. Table~\ref{Ntn:Dimensions-and-characters} (see \cite[Table~1]{PP2020TAMS}) gives the dimensions and characters of some irreducible representations of $S_n$ which will be used in our proof of Theorem \ref{Thm:main-aldous-threshold}. We assume $n\ge6$ in this table. 

The \emph{sign} of $\sigma\in S_n$, denoted by $\sgn(\sigma)$, is $1$ or $-1$ depending on whether $\sigma$ is an even or odd permutation, respectively. Since the sign is constant on a conjugacy class, for $\gamma\vdash n$ we also write $\sgn(\gamma)$ for the sign of a permutation of cycle type $\gamma$. Note that, for every $\sigma\in S_n$, we have $\chi_{(1^n)}(\sigma)=\tilde{\chi}_{(1^n)}(\sigma)=\sgn(\sigma)$ and $\chi_{(n)}(\sigma)=\tilde{\chi}_{(n)}(\sigma)=1$, justifying the notions of sign and trivial representations. 

Since characters are class functions, for $\gamma\vdash n$ we write
$\chi_\zeta(\gamma)$ and $\tilde{\chi}_\zeta(\gamma)$ for their
values on permutations of cycle type $\gamma$. Note that $\chi_\zeta(e)=\dim\rho_\zeta$ is the dimension of $\rho_\zeta$. The general character bound $|\chi_\zeta(\gamma)|\le\chi_\zeta(e)$ implies that
$\tilde{\chi}_\zeta(\gamma)\in[-1,1]$ for all $\zeta,\gamma\vdash n$. The \emph{conjugate}, or \emph{transpose}, of
$\zeta=(\zeta_1,\zeta_2,\ldots)\vdash n$ is denoted by $\zeta'=(\zeta_1',\zeta_2',\ldots)$;
its Young diagram is obtained by transposing the Young diagram of $\zeta$.
Thus $\zeta_i'$ is the length of the $i$-th column of $\zeta$. The characters $\chi_{\zeta}$ and $\chi_{\zeta'}$ are related as follows.  

\begin{lemma}[{\cite[2.1.8]{JK1981AW}}]\label{Lem:2.1}
For any $\zeta,\gamma\vdash n$, we have
$\chi_{\zeta'}(\gamma)=\sgn(\gamma)\chi_\zeta(\gamma)$.
\end{lemma}

\begin{table}
\centering
\begin{tabular}{|c|c|c|}
\hline
$\zeta$ & $\dim\rho_\zeta=\chi_{\zeta}(e)$ & $\chi_{\zeta}(\sigma)$ when $c_i(\sigma)=c_i$\tabularnewline
\hline
\hline
$\left(n\right)$ & $1$ & $1$\tabularnewline
\hline
$\left(n-1,1\right)$ & $n-1$ & $c_{1}-1$\tabularnewline
\hline
$\left(n-2,2\right)$ & $\frac{n\left(n-3\right)}{2}$ & $\frac{c_{1}\left(c_{1}-3\right)}{2}+c_{2}$\tabularnewline
\hline
$\left(n-2,1,1\right)$ & $\frac{\left(n-1\right)\left(n-2\right)}{2}$ & $\frac{\left(c_{1}-1\right)\left(c_{1}-2\right)}{2}-c_{2}$\tabularnewline
\hline
$\left(n-3,3\right)$ & $\frac{n\left(n-1\right)\left(n-5\right)}{6}$ & $\frac{c_{1}\left(c_{1}-1\right)\left(c_{1}-5\right)}{6}+\left(c_{1}-1\right)c_{2}+c_{3}$\tabularnewline
\hline
$\left(n-3,2,1\right)$ & $\frac{n\left(n-2\right)\left(n-4\right)}{3}$ & $\frac{c_{1}\left(c_{1}-2\right)\left(c_{1}-4\right)}{3}-c_{3}$\tabularnewline
\hline
$\left(n-3,1,1,1\right)$ & $\frac{\left(n-1\right)\left(n-2\right)\left(n-3\right)}{6}$ & $\frac{\left(c_{1}-1\right)\left(c_{1}-2\right)\left(c_{1}-3\right)}{6}-\left(c_{1}-1\right)c_{2}+c_{3}$\tabularnewline
\hline
\end{tabular}
\caption{Dimensions and characters of irreducible representations with at
most three boxes outside the first row.}
\label{Ntn:Dimensions-and-characters}
\end{table}
\FloatBarrier

For $\zeta\vdash n$, set
\[
r_{\rm row}(\zeta):=n-\zeta_1,
\quad
r_{\rm col}(\zeta):=n-\zeta'_1,
\quad
r(\zeta):=\min\{r_{\rm row}(\zeta),r_{\rm col}(\zeta)\}.
\]
For a positive integer $r$, define
\[
\mathcal{P}^{r}(n):=\{\zeta\vdash n:r(\zeta)=r\},
\quad
\mathcal{P}^{\ge r}(n):=\{\zeta\vdash n:r(\zeta)\ge r\}.
\]

We will use the following estimates in our proof of Theorem \ref{Thm:main-aldous-threshold}.

\begin{lemma}[cf.~{\cite[Proposition 2.3]{PP2020TAMS}}]\label{Lem:PPmax}
	There exists a positive integer $N_2$ such that for every $n\ge N_2$ and every $\gamma\vdash n$ with $c_1(\gamma)\ge 2$, we have
	\[
	\max_{\substack{\zeta\vdash n \\ \zeta \notin \{(n),(1^n)\}}}
	\tilde{\chi}_\zeta(\gamma)
	=\tilde{\chi}_{(n-1,1)}(\gamma).
	\]
\end{lemma}

\begin{lemma}[cf.~{\cite[Lemma 3.2]{KLS2024FMS}}]\label{Lem:level-dimension}
There exists a positive integer $N_3$ such that, for every
integer $n>N_3$, every integer $d\ge1$ with $d\le \frac{n}{200}$, and every
$\zeta\vdash n$ with $r(\zeta)\ge d$, we have
\[
\dim\rho_\zeta\ge
\left(\frac{n}{\mathrm e d}\right)^d,
\]
where $\mathrm e$ denotes Euler's number.
\end{lemma}

For a nonempty conjugacy-invariant connection set
$S\subseteq S_n\setminus\{e\}$ and $\zeta\vdash n$, define
\[
\lambda_\zeta(S):=\sum_{\sigma\in S}\tilde{\chi}_\zeta(\sigma), \quad \tilde{\lambda}_\zeta(S):=\frac{\lambda_\zeta(S)}{|S|}.
\]
In view of \eqref{eq:muj}, $\lambda_\zeta(S)$ is the eigenvalue of $\mathrm{Cay}(S_n,S)$ associated with $\rho_\zeta$, and $\tilde{\lambda}_\zeta(S)$ is its normalization by the valency of the graph. The following is an immediate consequence of Lemma \ref{Lem:level-dimension}.

\begin{lemma}\label{Lem:level-support-average}
Let $N_3$ be as in Lemma~\ref{Lem:level-dimension}. Then, for every
$n>N_3$, every integer $d\ge1$ with
$d\le \frac{n}{200}$, every $\zeta\vdash n$ with $r(\zeta)\ge d$, and every nonempty
conjugacy-invariant set $S\subseteq S_n$, we have
\begin{equation}\label{Eqn:level-set-normalized}
|\tilde{\lambda}_\zeta(S)|
\le
\left(\frac{\mathrm e d}{n}\right)^d
\sqrt{\frac{n!}{|S|}}.
\end{equation}
In particular, for every $\delta>0$, if $|S|\ge\delta n!$, then
\[
|\tilde{\lambda}_\zeta(S)|
\le\frac{(\mathrm e d)^d}{\sqrt{\delta}\,n^d}.
\]
\end{lemma}

\begin{proof}
Character orthogonality gives $\sum_{\sigma\in S_n}|\chi_\zeta(\sigma)|^2=n!$.
Hence Cauchy--Schwarz yields
\[
|\tilde{\lambda}_\zeta(S)|
=\frac{1}{|S|\chi_\zeta(e)}
\left|\sum_{\sigma\in S}\chi_\zeta(\sigma)\right|
\le
\frac{1}{\chi_\zeta(e)}\sqrt{\frac{n!}{|S|}}.
\]
Lemma~\ref{Lem:level-dimension} gives
$\chi_\zeta(e)\ge(n/(\mathrm e d))^d$ for every $n>N_3$,
which proves \eqref{Eqn:level-set-normalized}.
\end{proof}

A \emph{Young tableau} $T$ of shape $\zeta \vdash n$ is a bijection between
the boxes of the Young diagram $\zeta$ and the set $[n]=\{1,2,\ldots,n\}$.
It is called a \emph{standard Young tableau} if its entries increase
strictly from left to right along each row and from top to bottom
along each column.
We denote the set of all standard Young tableaux of shape $\zeta$
by $\mathrm{Tab}(\zeta)$. It is well known that the dimension of $\rho_\zeta$ is $|\mathrm{Tab}(\zeta)|$. The \emph{content} of a box $(i,j)$ in the Young diagram of $\zeta$ is defined to be $j-i$. For each positive integer $m$, define
$$
\mathcal{C}_m(\zeta):=\sum_{(i,j)\in\zeta}(j-i)^m.
$$
For a Young tableau $T$ of shape $\zeta$, if the box containing $t\in[n]$ lies in row $i(t)$ and column $j(t)$, then
$$
C(T,t):=j(t)-i(t)
$$
is the content of the box containing $t$. 

The \emph{Jucys-Murphy elements} (\cite{J1974RMP,M1981JA}) in the group algebra $\mathbb{C}S_n$
are defined by 
\begin{equation}
\label{eq:JM}
X_1:=0, \quad X_t:=(1,t)+(2,t)+\cdots+(t-1,t), \quad t=2,3,\ldots,n.
\end{equation}
The Jucys-Murphy elements commute, and a standard
result gives a simultaneous eigenbasis for their action on the
representation space of $\rho_\zeta$, indexed by the standard Young
tableaux of shape $\zeta$; see \cite[Sections~3.3.1 and~3.4.2]{CST2010CUP}.
Writing $w_T$ for the simultaneous eigenvector indexed by
$T\in\mathrm{Tab}(\zeta)$, the identification of the joint spectrum
with the content vectors \cite[Theorem~3.3.7]{CST2010CUP} gives
\begin{equation}\label{Eqn:jucys-murphy-content-action}
X_t w_T=C(T,t)w_T,\quad
T\in\mathrm{Tab}(\zeta),\quad t=1,2,\ldots,n.
\end{equation}

A \emph{derangement} is a permutation with no fixed points. Let $\mathcal{D}_m$ denote the set of derangements of an $m$-element set, and let $D_m:=|\mathcal{D}_m|$, with $D_0=1$ and $D_1=0$. It is known that
\begin{equation}
\label{eq:Dk}
D_k=kD_{k-1}+(-1)^k\ \text{ for }\ k\ge2, \quad D_k=k!\sum_{i=0}^k \frac{(-1)^i}{i!}\ \text{ for }\ k \ge 0.
\end{equation}
Hence $D_k/k!\to \mathrm e^{-1}$ as $k\to\infty$.

\begin{lemma}\label{Lem:basic-restricted-support-sums}
For $2\le i\le k\le n$, the following identities hold:
\[
|\Supp_n(k)|
=
\binom{n}{k} D_k;
\]
\[
\sum_{\sigma\in\Supp_n(k)}c_i(\sigma)
=
\binom{n}{k}
\frac{k!}{i(k-i)!}
D_{k-i};
\]
\[
\sum_{\sigma\in\Supp_n(k)}\sgn(\sigma)
=
\binom{n}{k}(-1)^{k-1}(k-1);
\]
\[
\sum_{\sigma\in\Supp_n(k)}
\sgn(\sigma)c_i(\sigma)
=
\binom{n}{k}
\frac{k!}{i(k-i)!}
(-1)^k(k-i-1).
\]
\end{lemma}

\begin{proof}
Let $s_0=1$ and $s_m=\sum_{\tau\in\mathcal{D}_m}\sgn(\tau)$ for $m\ge1$. Then $s_m=(-1)^{m-1}(m-1)$ by the classical identity of Olds~\cite{O1950AMM}.

Choose first the $k$-element support, giving $\binom{n}{k}$ choices.
On each fixed support, the permutations in $\Supp_n(k)$ are precisely
the derangements of the support. Hence there are $D_k$ such
permutations, while their signed sum is $s_k$. This proves the first and third identities.

Count pairs $(\sigma,C)$ consisting of $\sigma\in\Supp_n(k)$ and a chosen $i$-cycle $C$ of $\sigma$. Once the support is fixed, there are
$\binom{k}{i}(i-1)!=k!/(i(k-i)!)$ choices for $C$, and the remaining
$k-i$ points must form a derangement. Thus the second identity follows.

The distinguished $i$-cycle has sign $(-1)^{i-1}$, and the
signed sum over the derangements of the remaining $k-i$ points is
$s_{k-i}$. If $k>i$, then
$s_{k-i}=(-1)^{k-i-1}(k-i-1)$, and hence the signed contribution for
each distinguished $i$-cycle is $(-1)^k(k-i-1)$. If $k=i$, the
remaining permutation is the unique permutation of the empty set, and
the same expression equals $(-1)^{k-1}$. Therefore, the last identity holds in all
cases.
\end{proof}

For later use, we record the following eigenvalue formulas involving
selected partitions in $\mathcal P^1(n)\cup\mathcal P^2(n)\cup\mathcal P^3(n)$ and $S=\Supp_n(k)$, where $n\ge6$ and $2\le k\le n$. 
Since $c_1(\sigma)=n-k$ for every $\sigma\in S$,
these formulas follow from Table~\ref{Ntn:Dimensions-and-characters}, Lemma~\ref{Lem:basic-restricted-support-sums} and Lemma~\ref{Lem:2.1} (for conjugate partitions). The formulas involving $D_{k-3}$ are stated for $k\ge3$; all others hold for $2\le k\le n$.

\begingroup
\allowdisplaybreaks[4]
\begin{align}
\lambda_{(n-1,1)}(S)
&=
\frac{n-k-1}{n-1}\binom{n}{k}D_k,
\label{Eqn:lambda-n-1-1}\\[1.5ex]
\lambda_{(n-2,2)}(S)
&=
\frac{\binom{n}{k}}{n(n-3)}
\left((n-k)(n-k-3)D_k+k(k-1)D_{k-2}\right),
\label{Eqn:full-22-layer}\\[1.5ex]
\lambda_{(n-3,3)}(S)
&=
\frac{\binom{n}{k}}{n(n-1)(n-5)}
\Big(
(n-k)(n-k-1)(n-k-5)D_k \notag\\
&\quad
+3(n-k-1)k(k-1)D_{k-2}
+2k(k-1)(k-2)D_{k-3}
\Big),
\label{Eqn:lambda-n-3-3}\\[1.5ex]
\lambda_{(n-3,2,1)}(S)
&=
\frac{\binom{n}{k}}{n(n-2)(n-4)}
\Big(
(n-k)(n-k-2)(n-k-4)D_k \notag\\
&\quad
-k(k-1)(k-2)D_{k-3}
\Big),
\label{Eqn:lambda-n-3-2-1}\\[1.5ex]
\lambda_{(n-3,1,1,1)}(S)
&=
\frac{\binom{n}{k}}{(n-1)(n-2)(n-3)}
\Big(
(n-k-1)(n-k-2)(n-k-3)D_k \notag\\
&\quad
-3(n-k-1)k(k-1)D_{k-2}
+2k(k-1)(k-2)D_{k-3}
\Big),
\label{Eqn:lambda-n-3-1-1-1}\\[1.5ex]
\lambda_{(n-2,2)'}(S)
&=
\frac{k-1}{n}\binom{n}{k}(-1)^k(2k-n),
\label{Eqn:lambda-n-2-2-conj}\\[1.5ex]
\lambda_{(n-2,1,1)'}(S)
&=
\frac{k-1}{(n-1)(n-2)}\binom{n}{k}(-1)^k
\left(-n^2+2nk-2k^2+3n-2\right),
\label{Eqn:lambda-n-2-1-1-conj}\\[1.5ex]
\lambda_{(n-3,3)'}(S)
&=
\frac{(-1)^k(k-1)\binom{n}{k}}{n(n-1)(n-5)}
\Big(
-(n-k)(n-k-1)(n-k-5) \notag\\
&\quad
+3(n-k-1)k(k-3)
+2k(k-2)(k-4)
\Big),
\label{Eqn:lambda-n-3-3-conj}\\[1.5ex]
\lambda_{(n-3,2,1)'}(S)
&=
\frac{(-1)^{k-1}(k-1)\binom{n}{k}}{n(n-2)(n-4)}
\Big(
(n-k)(n-k-2)(n-k-4) \notag\\
&\quad
+k(k-2)(k-4)
\Big),
\label{Eqn:lambda-n-3-2-1-conj}\\[1.5ex]
\lambda_{(n-3,1,1,1)'}(S)
&=
\frac{(-1)^k(k-1)\binom{n}{k}}{(n-1)(n-2)(n-3)}
\Big(
-(n-k-1)(n-k-2)(n-k-3) \notag\\
&\quad
-3(n-k-1)k(k-3)
+2k(k-2)(k-4)
\Big).
\label{Eqn:lambda-n-3-1-1-1-conj}
\end{align}
\endgroup

Unless otherwise specified, asymptotic notation refers to the
indicated variable tending to infinity. We write $f=o(g)$ if
$f/g\to0$, and $f=O(g)$ if $|f|\le C|g|$ for some constant
$C>0$ and all sufficiently large values of that variable.

\section{$\mathcal P^{\ge3}(n)$ at support sizes $4\le k\le n-6$}
\label{Sec:intermediate-support}

This section treats the intermediate support sizes $4\le k\le n-6$ for
all partitions in $\mathcal{P}^{\ge3}(n)$. The remaining support sizes
and partitions are handled in Sections~\ref{Sec:remaining-support}
and~\ref{Sec:remaining-partitions}.

\subsection{$\mathcal P^3(n)$ at support sizes $4\le k\le n-5$}

We will use the values $D_4=9$, $D_5=44$, and $D_6=265$ several times. Applying the recurrence in \eqref{eq:Dk} repeatedly, we obtain
\begin{align}
k(k-1)D_{k-2}
&=D_k+(-1)^k(k-1), \label{Eqn:temp-exact-Dk-1} \\
k(k-1)(k-2)D_{k-3}
&=D_k-(-1)^k(k-1)^2. \label{Eqn:temp-exact-Dk-2}
\end{align}

\begin{lemma}\label{Lem:derangement-bounds}
We have $D_k\ge k!/3$ for all $k\ge3$. Consequently,
\begin{enumerate}[\rm(a)]
\item $D_k\ge k-1$ for all $k\ge1$, and $D_k\ge k$ for all $k \ge 4$;
\item $D_k\ge k(k-1)$ and $D_k\ge\frac12k(k-1)(k-2)$ for all $k\ge5$;
\item $D_k\ge k^4$ for all $k\ge8$.
\end{enumerate}
\end{lemma}

\begin{proof}
Since $D_k/k!=\sum_{j=0}^k(-1)^j/j!$ by \eqref{eq:Dk}, the alternating-series estimate gives $D_k/k!\ge1-1+1/2-1/6=1/3$ for $k\ge3$. For (a), $D_1=0$ and $D_2=1$ give the first two cases, while
$k!/3 = k-1$ for $k = 3$ and $k!/3 \ge k$ for $k\ge 4$. For (b), if $k\ge5$, then
$k!/3\ge k(k-1)$ and $k!/3\ge\frac12k(k-1)(k-2)$ because
$(k-2)!\ge3$ and $(k-3)!\ge3/2$, respectively. For (c),
$D_8 \ge 8!/3>8^4$, and the ratio of successive terms of $k!/(3k^4)$ is
$k^4/(k+1)^3>1$ for $k\ge8$.
\end{proof}

\begin{lemma}\label{Lem:dominance-principal-partitions}
Let $S=\Supp_n(k)$, where $n \ge 13$ and $4\le k\le n-5$. Then
\[
\lambda_{(n-3,3)}(S)>\max\bigl\{\lambda_{(n-3,2,1)}(S),\lambda_{(n-3,1,1,1)}(S)\bigr\}.
\]
\end{lemma}

\begin{proof}
Set $c=n-k$ and $q(c)=c^3-6c^2+8c-1$ (see \eqref{eq:qx}). Substituting
\eqref{Eqn:temp-exact-Dk-1} and
\eqref{Eqn:temp-exact-Dk-2} into \eqref{Eqn:lambda-n-3-3}--\eqref{Eqn:lambda-n-3-1-1-1} and putting the differences over a
common denominator gives
\begin{align*}
\lambda_{(n-3,3)}(S)-\lambda_{(n-3,2,1)}(S)
&=\frac{3\binom{n}{k}}{n(n-1)(n-2)(n-4)(n-5)}
F_1(n,k),\\
\lambda_{(n-3,3)}(S)-\lambda_{(n-3,1,1,1)}(S)
&=\frac{6\binom{n}{k}}{n(n-1)(n-2)(n-3)(n-5)}
F_2(n,k),
\end{align*}
where
\begin{align*}
F_1(n,k)
&=q(c)D_k+(n^2-6n+8)(c-1)(-1)^k(k-1)-(n^2-6n+7)(-1)^k(k-1)^2,\notag\\
F_2(n,k)
&=q(c)D_k+(n^2-5n+3)(c-1)(-1)^k(k-1)
-2(-1)^k(k-1)^2.
\end{align*}
Since all prefactors are positive, it suffices to prove
$F_1(n,k)>0$ and $F_2(n,k)>0$.

Since $k\le n-5$, we have $c\ge5$. Hence $q(c)\ge c^3/10$ because
$q(c)-c^3/10=(9/10)c^3-6c^2+8c-1$ is positive at $c=5$ and
increasing thereafter.

Assume first that $k\ge7$. Then $|F_1(n,k)-q(c)D_k|<n^2(k-1)((c-1)+(k-1))<kn^3$ and $|F_2(n,k)-q(c)D_k|\le n^2(c-1)(k-1)+2(k-1)^2<kn^3$. This together with Lemma~\ref{Lem:derangement-bounds} gives $F_j(n,k)>q(c)D_k-kn^3\ge c^3k!/30-kn^3$ for $j=1,2$. Since $c\ge5$, we have $n=c+k\le c(1+k/5)$, so it is enough to show $k!/30>k(1+k/5)^3$. This holds at $k=7$ as $7!/30=168>7(12/5)^3$, and the ratio of successive terms of
$k!/(30k(1+k/5)^3)$ is $k((k+5)/(k+6))^3>1$ for $k\ge7$.
Hence $F_1(n,k),F_2(n,k)>0$ for every $k\ge7$.

It remains to check $k=4,5,6$. Substitution of
$D_4=9$, $D_5=44$, and $D_6=265$ gives the following table:
\[
\begin{array}{c|cc}
k&F_1(n,k)&F_2(n,k)\\ \hline
4&12c(c-4)(c-1)&12(c-2)(c-1)^2\\[1mm]
5&20c(c-3)(2c-7)&40c(c^2-7c+9)\\[1mm]
6&30(9c^3-53c^2+66c-16)&30(9c^3-52c^2+71c-12)
\end{array}
\]
Since $n\ge13$, for $k=4,5,6$ we have $c\ge9$, $c\ge8$, and $c\ge7$, respectively. The displayed expressions are positive throughout these ranges; for the last row in the table, both cubic polynomials are increasing for $c\ge7$ and positive at $c=7$. Therefore, $F_1(n,k),F_2(n,k)>0$ for $k=4,5,6$, completing the proof. 
\end{proof}

\begin{lemma}\label{Lem:k_ge_4_dominance}
Let $S=\Supp_n(k)$, where $4\le k\le n-5$. Then
\[
\lambda_{(n-3,3)}(S) \ge
\max\bigl\{\lambda_{(n-3,3)'}(S),\lambda_{(n-3,2,1)'}(S),
\lambda_{(n-3,1,1,1)'}(S)\bigr\}.
\]
The inequality is strict if $4\le k\le n-6$.
\end{lemma}

\begin{proof}
Set $c=n-k$. Then $c \ge 5$ as $k\le n-5$. Let
\[
W_1:=\frac{c(c-1)(c-5)}{6},
\quad
W_2:=\frac{(c-1)k(k-1)}{2},
\quad
W_3:=\frac{k(k-1)(k-2)}{3}.
\]
Then $W_1\ge0$ (with equality if and only if $c=5$) and $W_2,W_3>0$. Set
$$
\beta_1:=(-1)^{k-1}(k-1),
\quad
\beta_2:=(-1)^k(k-3), 
\quad
\beta_3:=(-1)^k(k-4).
$$
The eigenvalue formulas \eqref{Eqn:lambda-n-3-3}, \eqref{Eqn:lambda-n-3-3-conj}, \eqref{Eqn:lambda-n-3-2-1-conj} and \eqref{Eqn:lambda-n-3-1-1-1-conj} take the form
\begin{align*}
\lambda_{(n-3,3)}(S)
&=\frac{6}{n(n-1)(n-5)}\binom{n}{k}B_0, \\
\lambda_{(n-3,3)'}(S)
&=\frac{6}{n(n-1)(n-5)}\binom{n}{k}B_1', \\
\lambda_{(n-3,2,1)'}(S)
&=\frac{3}{n(n-2)(n-4)}\binom{n}{k}B_2', \\
\lambda_{(n-3,1,1,1)'}(S)
&=\frac{6}{(n-1)(n-2)(n-3)}\binom{n}{k}B_3',
\end{align*}
where
\begin{align*}
B_0&=W_1D_k+W_2D_{k-2}+W_3D_{k-3}, \quad B_1'=W_1\beta_1+W_2\beta_2+W_3\beta_3, \\
B_2'&=(2W_1+c)\beta_1-W_3\beta_3, \quad B_3'=(W_1+c-1)\beta_1-W_2\beta_2+W_3\beta_3.
\end{align*}
It is straightforward to show that if 
\begin{equation}\label{Eqn:three-B-comparisons}
B_0-B_1'\ge0,\quad2B_0-B_2'\ge0,\quad B_0-B_3'\ge0
\end{equation}
then $\lambda_{(n-3,3)}(S)\ge\lambda_\zeta(S)$ for every $\zeta\in\{(n-3,3)',(n-3,2,1)',(n-3,1,1,1)'\}$. Since $W_2>0$ and $D_{k-2}\ge1$, we have $B_0>0$. Moreover,
\[
n(n-2)(n-4)>n(n-1)(n-5),\quad
(n-1)(n-2)(n-3)>n(n-1)(n-5).
\]
In fact, the last two inequalities in \eqref{Eqn:three-B-comparisons} give
\[
\begin{aligned}
\lambda_{(n-3,2,1)'}(S)
&\le\frac{6\binom{n}{k}B_0}{n(n-2)(n-4)}
<\lambda_{(n-3,3)}(S),\\
\lambda_{(n-3,1,1,1)'}(S)
&\le\frac{6\binom{n}{k}B_0}{(n-1)(n-2)(n-3)}
<\lambda_{(n-3,3)}(S).
\end{aligned}
\]
If $B_0-B_1'>0$, then $\lambda_{(n-3,3)}(S)>\lambda_{(n-3,3)'}(S)$.
Therefore, it suffices to prove \eqref{Eqn:three-B-comparisons}. 

First, by the inequalities in Lemma~\ref{Lem:derangement-bounds} we can easily see that 
\begin{equation}\label{Eqn:four-ineq}
	D_k>2|\beta_1|,\quad D_{k-2}\ge|\beta_2|,\quad D_{k-3}\ge|\beta_3|.
\end{equation}
It follows that $B_0-B_1'=W_1(D_k-\beta_1)+W_2(D_{k-2}-\beta_2)+W_3(D_{k-3}-\beta_3) \ge 0$ and so the first inequality in~\eqref{Eqn:three-B-comparisons} is proved. If $c\ge6$, then $W_1>0$ and $D_k-\beta_1>0$, giving $B_0-B_1'>0$. Now $2B_0-B_2'=2W_1(D_k-\beta_1)+2W_2D_{k-2}+W_3(2D_{k-3}+\beta_3)-c\beta_1 \ge 2W_1(D_k-\beta_1)+2W_2D_{k-2}-c\beta_1$ as $2D_{k-3}+\beta_3\ge0$ by \eqref{Eqn:four-ineq}.
If $c\ge6$, then $2W_1>c$ and hence, by Lemma~\ref{Lem:derangement-bounds}, 
$2B_0-B_2'>c(D_k-\beta_1)-c\beta_1=c(D_k-2\beta_1) \ge c(k!/3 - 2(k-1))>0$ as $k\ge4$. If $c=5$, then $W_1=0$, $W_2=2k(k-1)$ and $D_{k-2}\ge1$ as $k\ge4$. Hence
$2B_0-B_2' \ge 2W_2D_{k-2}-5\beta_1 \ge 4k(k-1)-5(k-1) > 0$ as $k \ge 4$. This proves the second inequality in~\eqref{Eqn:three-B-comparisons}. Finally, $B_0-B_3'=W_1(D_k-\beta_1)+W_2(D_{k-2}+\beta_2)+W_3(D_{k-3}-\beta_3)-(c-1)\beta_1$.
If $c\ge6$, then $W_1 \ge c-1$ and, by \eqref{Eqn:four-ineq}, $B_0-B_3' \ge (c-1)(D_k-\beta_1) -(c-1)\beta_1 = (c-1)(D_k-2\beta_1)>0$. If $c=5$, then $W_1=0$ and $B_0-B_3'=W_2(D_{k-2}+\beta_2)+W_3(D_{k-3}-\beta_3)-4\beta_1$, which is positive when $k=4$ (as $\beta_1=-3$ in this case) and is equal to $24$ when $k=5$. When $k\ge6$, by part (a) of Lemma~\ref{Lem:derangement-bounds},  $D_{k-2} \ge k- 2 = |\beta_2| + 1$ and hence, by \eqref{Eqn:four-ineq}, $B_0-B_3' \ge W_2(D_{k-2}+\beta_2)-4\beta_1 \ge W_2 - 4\beta_1 = 2k(k-1) - 4\beta_1 > 0$, establishing the third inequality in \eqref{Eqn:three-B-comparisons}.
\end{proof}

\subsection{$\mathcal P^{\ge3}(n)$ at support size $k=n-6$}

The following lemma will serve as the base case for the branching
argument in the next subsection.

\begin{lemma}\label{Cor:fix-6-dominate}
There exists an integer $N_4\ge13$ such that, for every $n\ge N_4$ and every $\zeta\in\mathcal{P}^{\ge3}(n)\setminus\{(n-3,3)\}$, we have $\lambda_{(n-3,3)}(\Supp_n(n-6)) > \lambda_\zeta(\Supp_n(n-6))$.
\end{lemma}

\begin{proof}
Write $S=\Supp_n(n-6)$. If $r(\zeta)=3$, then $\zeta\in\{(n-3,2,1),(n-3,1,1,1),(n-3,3)',(n-3,2,1)',(n-3,1,1,1)'\}$. Lemmas~\ref{Lem:dominance-principal-partitions}
and~\ref{Lem:k_ge_4_dominance} give
$\lambda_\zeta(S)<\lambda_{(n-3,3)}(S)$ for $n \ge 13$.

Now suppose that $r(\zeta)\ge4$. Since
$|S|/n!=D_{n-6}/6!(n-6)!$,
Lemma~\ref{Lem:derangement-bounds} gives $|S|/n!\ge1/(3\cdot6!)$
for $n\ge9$. Thus Lemma~\ref{Lem:level-support-average} with $d=4$
gives $|\tilde{\lambda}_\zeta(S)|\le10^6/n^4$ for sufficiently large
$n$, independently of $\zeta$, since
$(4\mathrm e)^4\sqrt{3\cdot6!}<12^4\cdot48<10^6$.
On the other hand,
Table~\ref{Ntn:Dimensions-and-characters} gives, for every
$\sigma\in S$,
\[
\tilde{\chi}_{(n-3,3)}(\sigma)
=\frac{30+30c_2(\sigma)+6c_3(\sigma)}{n(n-1)(n-5)}
\ge \frac{30}{n^3}.
\]
Therefore, $\tilde{\lambda}_{(n-3,3)}(S)\ge30/n^3>10^6/n^4$ for sufficiently large $n$. Multiplying by $|S|$
proves the desired strict inequality. Taking $N_4$ sufficiently large proves the lemma.
\end{proof}

\subsection{An inductive step}

The argument in this subsection is based on
\cite[Section~2.1]{PP2020TAMS}, where it was shown that
$\tilde{\chi}_{(n-1,1)}(\sigma)\ge\tilde{\chi}_\zeta(\sigma)$
for every $\zeta\vdash n$ other than $(n)$ and $(1^n)$
when $\sigma$ has at least two fixed points and $n$ is
sufficiently large.
Their proof proceeds by induction on $n$ using the
branching rule, with the support size of $\sigma$ fixed.
We adapt this argument to compare
$\lambda_{(n-3,3)}(\Supp_n(k))$ with
$\lambda_\zeta(\Supp_n(k))$ for
$\zeta\in\mathcal P^{\ge3}(n)$ by summing over permutations
of support size $k$ and their fixed points.

For a partition $\gamma\vdash n$ with $c_1(\gamma)\ge1$, let
$\widetilde{\gamma}\vdash n-1$ denote the partition obtained by
removing one part of size $1$. Thus $c_1(\widetilde{\gamma})=c_1(\gamma)-1$ and $c_i(\widetilde{\gamma})=c_i(\gamma)$ for every $i\ge2$. The branching rule gives
\[
\chi_\zeta(\gamma)=\sum_{\zeta-\square}
\chi_{\zeta-\square}(\widetilde{\gamma}),
\]
where the sum is over partitions obtained from $\zeta$ by removing
one removable box. Dividing this identity by $\dim\rho_\zeta$ gives the following lemma, which will be used later.

\begin{lemma}[{\cite[Lemma~2.8]{PP2020TAMS}}]\label{Lem:normalized-branching-rule}
Let $\gamma\vdash n$ satisfy $c_1(\gamma)\ge1$, and let
$\widetilde{\gamma}\vdash n-1$ be obtained from $\gamma$ by deleting
one part of size $1$. For every $\zeta\vdash n$,
\[
\tilde{\chi}_\zeta(\gamma)
=
\sum_{\eta=\zeta-\square}
w_\eta\,\tilde{\chi}_\eta(\widetilde{\gamma}),
\quad
w_\eta=\frac{\dim\rho_\eta}{\dim\rho_\zeta}>0,
\]
where the sum is over the partitions $\eta\vdash n-1$ obtained by
removing one removable box from $\zeta$. Moreover, $\sum_{\eta=\zeta-\square}w_\eta=1$.
\end{lemma}

The branching step compares the normalized character of $(n-3,3)$ in
$S_n$ with that of $(n-4,3)$ after one fixed point is deleted. In view of the sixth row in Table \ref{Ntn:Dimensions-and-characters}, this comparison in terms of
the cycle counts is given in the following elementary inequality.

\begin{lemma}\label{Prop:aldous_ineq}
Let $n\ge7$, and let $c_1,c_2,c_3$ be nonnegative integers such that
$c_1+2c_2+3c_3\le n$. If $5\le c_1<n$, then
\[
\frac{c_1(c_1-1)(c_1-5)+6(c_1-1)c_2+6c_3}
{n(n-1)(n-5)}
>
\frac{(c_1-1)(c_1-2)(c_1-6)+6(c_1-2)c_2+6c_3}
{(n-1)(n-2)(n-6)}.
\]
\end{lemma}

\begin{proof}
Since $n\ge7$, both denominators are positive. Let $A$ and $B$ denote the numerators on the left- and right-hand sides, respectively. After cross-multiplication and cancellation of the common factor $n-1$,
it suffices to prove that $F(n)>0$, where $F(n) = A(n-2)(n-6) - B n(n-5) = (A-B)n(n-5) - 3A(n-4)$. We have $A-B=3(c_1-1)(c_1-4)+6c_2$. Hence $F(n)/3 =\bigl((c_1-1)(c_1-4)+2c_2\bigr)n(n-5)
-\bigl(c_1(c_1-1)(c_1-5)+6(c_1-1)c_2+6c_3\bigr)(n-4)$.
Set $u=n-c_1-2c_2-3c_3$. Then $6c_3=2(n-c_1-2c_2-u)$, and substitution yields
$F(n)/3=P(n)+2u(n-4)$, where $P(n)=(c_1-1)(c_1-4)n(n-5)-c_1(c_1-1)(c_1-5)(n-4)+2c_2n(n-5)-6(c_1-1)c_2(n-4)
-2(n-c_1-2c_2)(n-4)$.
Since $u\ge0$ and $n\ge7$ by our assumption, it suffices to prove that
$P(n)>0$. We can write $P(n)=(n-c_1-2c_2)W(n)+2c_2(W(n)+V(n))$, where
$$
W(n)=(c_1^2-5c_1+2)n-(4c_1^2-24c_1+12),\quad V(n)=n^2-3c_1n+12c_1-20.
$$
Since $n-c_1-2c_2 \ge 3c_3 \ge 0$ and $2c_2 \ge 0$ by our assumption, and $(n-c_1-2c_2)+2c_2=n-c_1>0$, it suffices to show that $W(n)>0$ and $W(n)+V(n)>0$.

Since the coefficient of $n$ in $W(n)$ is positive,
$W(n)\ge W(c_1)=c_1^3-9c_1^2+26c_1-12$.
The polynomial on the right is positive at $c_1=5$ and increasing for
$c_1\ge5$. Hence $W(n)>0$ when $n\ge c_1\ge5$. Now $W(n)+V(n)=n^2+(c_1^2-8c_1+2)n-4c_1^2+36c_1-32$.
If $c_1=5$, then $W(n)+V(n)=n^2-13n+48>0$ for every $n\ge7$.
If $c_1\ge6$, then by calculus $W(n)+V(n)$ is increasing for $n\ge c_1$ and $W(c_1)+V(c_1)=c_1^3-11c_1^2+38c_1-32 > 0$. Hence $W(n)+V(n)>0$ when $n\ge c_1 \ge 6$.
Consequently, $P(n)>0$ and hence $F(n)>0$.
\end{proof}

The following lemma is an inductive step towards our comparison of $\lambda_{(n-3,3)}$ and $\lambda_{\zeta}$.

\begin{lemma}\label{Lem:branching-domination-n33}
For any $n\ge13$ and $4\le k\le n-5$, if $\lambda_{(n-4,3)}(\Supp_{n-1}(k)) \ge \lambda_{\eta}(\Supp_{n-1}(k))$ for every $\eta\in\mathcal{P}^{\ge3}(n-1)$, then  $\lambda_{(n-3,3)}(\Supp_n(k)) \ge \lambda_{\zeta}(\Supp_n(k))$ for
every $\zeta\in\mathcal{P}^{\ge3}(n)\setminus\{(n-3,3)\}$.
The latter inequality is strict if $k\le n-6$.
\end{lemma}

\begin{proof}
Denote $S=\Supp_n(k)$ and $S^*=\Supp_{n-1}(k)$. Suppose that $\lambda_{\eta}(S^*)\le\lambda_{(n-4,3)}(S^*)$ for every $\eta\in\mathcal{P}^{\ge3}(n-1)$. Let $\zeta\in\mathcal{P}^{\ge3}(n)\setminus\{(n-3,3)\}$.

If $r(\zeta)=3$, then $\zeta\in\{(n-3,2,1),(n-3,1,1,1),(n-3,3)',(n-3,2,1)',(n-3,1,1,1)'\}$, and hence $\lambda_\zeta(S)\le\lambda_{(n-3,3)}(S)$ by Lemmas~\ref{Lem:dominance-principal-partitions} and~\ref{Lem:k_ge_4_dominance}, with strict inequality if $k\le n-6$, as desired.

In the remaining proof we assume that $r(\zeta)\ge4$. For $\sigma\in S$ and $x\in\fix(\sigma)$, identify
$[n]\setminus\{x\}$ with $[n-1]$ and let $\sigma_x\in S_{n-1}$ denote
the corresponding restriction of $\sigma$. Lemma~\ref{Lem:normalized-branching-rule} gives
\[
\tilde{\chi}_\zeta(\sigma)
=
\sum_{\eta=\zeta-\square}w_\eta\tilde{\chi}_\eta(\sigma_x),
\]
where $\sum_{\eta=\zeta-\square}w_\eta=1$ and $w_\eta>0$. Note that the weights $w_\eta$ depend only on $\zeta$ and $\eta$ and are independent of $\sigma$ and $x$. Since every $\sigma \in S$
has exactly $c_1(\sigma) = n-k$ fixed points, summing the above identity over
all $x \in \fix(\sigma)$ gives
\[
(n-k) \tilde{\chi}_\zeta(\sigma)
= \sum_{x\in\fix(\sigma)}
\sum_{\eta=\zeta-\square}
w_\eta \tilde{\chi}_\eta(\sigma_x).
\]
Summing this over all $\sigma \in S$ and exchanging the order of summation gives
\[
(n-k) \lambda_\zeta(S) = \sum_{\eta=\zeta-\square} w_\eta \sum_{x=1}^n \sum_{\substack{\sigma \in S \\ \sigma(x)=x}} \tilde{\chi}_\eta(\sigma_x).
\]
For a fixed $x$, the restriction map $\sigma\mapsto\sigma_x$ from $\{\sigma\in S:\sigma(x)=x\}$ to $S^*$
is a bijection. Hence $\sum_{\sigma\in S,\,\sigma(x)=x}\tilde{\chi}_\eta(\sigma_x)=\lambda_\eta(S^*)$.
Summing over the $n$ choices of $x$ yields
\begin{equation}\label{Eqn:convex-lambda}
\lambda_\zeta(S) = \frac{n}{n-k} \sum_{\eta=\zeta-\square} w_\eta \lambda_\eta(S^*).
\end{equation}

Since $r(\zeta)\ge4$, both $r_{\rm row}(\zeta)$ and
$r_{\rm col}(\zeta)$ are at least $4$. Removing one box decreases
each of these two quantities by at most $1$. Hence every branch
satisfies $\eta\in\mathcal{P}^{\ge3}(n-1)$. Since
$\lambda_\eta(S^*)\le\lambda_{(n-4,3)}(S^*)$ by our assumption and $\sum_{\eta=\zeta-\square}w_\eta=1$, by \eqref{Eqn:convex-lambda} we obtain that   
\begin{equation}\label{Eqn:branching-eigenvalue-upper-bound}
\lambda_\zeta(S) \le \frac{n}{n-k} \lambda_{(n-4,3)}(S^*).
\end{equation}
Since $k\le n-5$, we have $5\le c_1(\sigma)=n-k<n$ for every $\sigma\in S$. By Lemma~\ref{Prop:aldous_ineq}, 
$\tilde{\chi}_{(n-3,3)}(\sigma)>
\tilde{\chi}_{(n-4,3)}(\sigma_x)$. Summing over the same pairs $(\sigma,x)$ and then reversing the order of summation gives
$$
(n-k) \lambda_{(n-3,3)}(S)
= \sum_{\sigma\in S}\sum_{x\in\fix(\sigma)}\tilde{\chi}_{(n-3,3)}(\sigma)
> \sum_{x=1}^n\sum_{\substack{\sigma\in S\\ \sigma(x)=x}}\tilde{\chi}_{(n-4,3)}(\sigma_x)
= n\lambda_{(n-4,3)}(S^*).
$$
Hence $\frac{n}{n-k} \lambda_{(n-4,3)}(S^*) < \lambda_{(n-3,3)}(S)$.
Combining this with~\eqref{Eqn:branching-eigenvalue-upper-bound}, we conclude that $\lambda_\zeta(S) < \lambda_{(n-3,3)}(S)$, as desired. 
\end{proof}

\subsection{Reducing to $\lambda_{(n-3,3)}$ for $\mathcal P^{\ge3}(n)$ on $\Supp_n(k)$}

\begin{lemma}\label{Cor:n33-N2-range}
Let $N_4$ be the integer given by Lemma~\ref{Cor:fix-6-dominate}.
If $n\ge N_4$ and $N_4-6\le k\le n-6$, then
$\lambda_{(n-3,3)}(\Supp_n(k)) > \lambda_\zeta(\Supp_n(k))$ for every
$\zeta\in\mathcal{P}^{\ge3}(n)\setminus\{(n-3,3)\}$.
\end{lemma}

\begin{proof}
Set $m=k+6$. The assumptions imply $N_4\le m\le n$ and
$k\ge N_4-6\ge7$. Since every permutation in $\Supp_m(k)$ has exactly
$m-k=6$ fixed points, by Lemma~\ref{Cor:fix-6-dominate}, $\lambda_\zeta(\Supp_m(k))<\lambda_{(m-3,3)}(\Supp_m(k))$ for every $\zeta\in\mathcal{P}^{\ge3}(m)\setminus\{(m-3,3)\}$.

We proceed by induction on the ambient degree. Suppose that for some $m\le j<n$, $\lambda_\zeta(\Supp_j(k))<\lambda_{(j-3,3)}(\Supp_j(k))$ for every $\zeta\in\mathcal{P}^{\ge3}(j)\setminus\{(j-3,3)\}$.
Since $j+1\ge m+1\ge14$ and $4\le k\le j-6<(j+1)-6$, by Lemma~\ref{Lem:branching-domination-n33}, $\lambda_\zeta(\Supp_{j+1}(k))<\lambda_{(j-2,3)}(\Supp_{j+1}(k))$ for every $\zeta\in\mathcal{P}^{\ge3}(j+1)\setminus\{(j-2,3)\}$. Therefore, by induction starting from the base case at $j=m$, we obtain the desired inequality at degree $n$.
\end{proof}

Lemma~\ref{Cor:n33-N2-range} treats the range
$N_4-6\le k\le n-6$. It remains to handle the range $4\le k\le N_4-7$; for
these finitely many values of $k$, we establish the required comparison using the branching formula together with the fact that the normalized character of $(n-3,3)$
tends to $1$.

\begin{lemma}\label{Lem:n33-eventual-domination}
For any integer $n_0\ge13$, there exists an integer $N_5(n_0)$ such that, for every $n\ge N_5(n_0)$, every integer $k$ with $4\le k\le n_0-5$, and every $\zeta\in\mathcal{P}^{\ge3}(n)$, we have
$\lambda_{(n-3,3)}(\Supp_n(k)) \ge \lambda_\zeta(\Supp_n(k))$.
\end{lemma}

\begin{proof}
Fix $k$ with $4\le k\le n_0-5$, and set
\[
\alpha_k
=
\max_{\eta\in\mathcal{P}^{\ge3}(n_0)}
\tilde{\lambda}_\eta\bigl(\Supp_{n_0}(k)\bigr).
\]
For every $\eta\in\mathcal{P}^{\ge3}(n_0)$, the irreducible
representation $\rho_\eta$ is faithful.
Since $\Supp_{n_0}(k)$
contains only nonidentity elements, we have
$\tilde{\chi}_\eta(\sigma)<1$ for every
$\sigma\in\Supp_{n_0}(k)$, and hence $\alpha_k<1$.

Suppose, to the contrary, that the desired inequality
does not hold eventually. By
Lemma~\ref{Lem:branching-domination-n33},
if it holds at some degree $m\ge n_0$, then it
holds at every larger degree. Consequently, for
every $j\ge n_0$, there exists
$\xi_j\in\mathcal{P}^{\ge3}(j)$ such that
\begin{equation}
\label{eq:xi-j-contrary}
\tilde{\lambda}_{\xi_j}(\Supp_j(k))
>
\tilde{\lambda}_{(j-3,3)}(\Supp_j(k)).
\end{equation}
We show by induction on $j$ that
$\tilde{\lambda}_\eta(\Supp_j(k))\le\alpha_k$ for every
$\eta\in\mathcal{P}^{\ge3}(j)$. The assertion at $j=n_0$ is the
definition of $\alpha_k$.
Assume it holds at degree $j-1$. If
$\eta\in\mathcal{P}^{\ge4}(j)$, then every branch
$\nu=\eta-\square$ lies in $\mathcal{P}^{\ge3}(j-1)$.
Equation~\eqref{Eqn:convex-lambda}, together with
$|\Supp_j(k)|=j|\Supp_{j-1}(k)|/(j-k)$, gives
\[
\tilde{\lambda}_\eta(\Supp_j(k))
=
\sum_{\nu=\eta-\square}
w_\nu\,
\tilde{\lambda}_\nu(\Supp_{j-1}(k)).
\]
Since the weights are positive and sum to $1$, and every
$\nu\in\mathcal{P}^{\ge3}(j-1)$, the induction hypothesis gives
$\tilde{\lambda}_\eta(\Supp_j(k))\le\alpha_k$.
For $\eta\in\mathcal{P}^{3}(j)$,
Lemmas~\ref{Lem:dominance-principal-partitions} and~\ref{Lem:k_ge_4_dominance}
give
$\tilde{\lambda}_\eta(\Supp_j(k))
\le\tilde{\lambda}_{(j-3,3)}(\Supp_j(k))$.
By \eqref{eq:xi-j-contrary}, $\xi_j\in\mathcal{P}^{\ge4}(j)$, and hence
$\tilde{\lambda}_{(j-3,3)}(\Supp_j(k))
<\tilde{\lambda}_{\xi_j}(\Supp_j(k))\le\alpha_k$.
Therefore, $\tilde{\lambda}_\eta(\Supp_j(k))\le\alpha_k$
for every $\eta\in\mathcal{P}^{\ge3}(j)$.

On the other hand, for $\sigma\in\Supp_j(k)$ we have
$c_1(\sigma)=j-k$, $c_2(\sigma)\le k/2$, and
$c_3(\sigma)\le k/3$.
Applying the character formula in Table~\ref{Ntn:Dimensions-and-characters}, we obtain
\[
\tilde{\chi}_{(j-3,3)}(\sigma)
=
\frac{(j-k)(j-k-1)(j-k-5)
+6(j-k-1)c_2(\sigma)+6c_3(\sigma)}
{j(j-1)(j-5)}
=
1+O_k(j^{-1}).
\]
Here the implied constant depends only on $k$ and is independent of
$j$ and $\sigma\in\Supp_j(k)$.
Hence $\tilde{\lambda}_{(j-3,3)}(\Supp_j(k))\to1$ as $j\to\infty$. This contradicts the bound
$\tilde{\lambda}_{(j-3,3)}(\Supp_j(k))\le\alpha_k<1$. 
Thus there exists an integer $m=m(k,n_0)\ge n_0$ such that $\tilde{\lambda}_{\zeta}(\Supp_m(k))\le\tilde{\lambda}_{(m-3,3)}(\Supp_m(k))$ for every $\zeta\in\mathcal{P}^{\ge3}(m)$.
Lemma~\ref{Lem:branching-domination-n33} then shows that it continues
to hold at every larger degree.

Set $N_5(n_0):=\max_{4\le k\le n_0-5}m(k,n_0)$. Then, for every $n\ge N_5(n_0)$, every $4\le k\le n_0-5$, and every $\zeta\in\mathcal{P}^{\ge3}(n)$, we have $\tilde{\lambda}_{\zeta}(\Supp_n(k))\le\tilde{\lambda}_{(n-3,3)}(\Supp_n(k))$, as required.
\end{proof}

Lemma~\ref{Cor:n33-N2-range} treats $N_4-6\le k\le n-6$,
while Lemma~\ref{Lem:n33-eventual-domination} covers
$4\le k\le N_4-7$, where $n_0$ in the latter is set to be
the integer $N_4$ in the former. Combining the two ranges,
we obtain the following result in which $N_6$ can be
chosen as $\max\{N_4,N_5(N_4)+1\}$.

\begin{theorem}\label{Thm:n33-intermediate-support-domination}
There exists an integer $N_6$ such that, for every $n\ge N_6$, every $k$ with $4\le k\le n-6$, and
every $\zeta\in\mathcal{P}^{\ge3}(n)\setminus\{(n-3,3)\}$, we have $\lambda_{(n-3,3)}(\Supp_n(k))> \lambda_\zeta(\Supp_n(k))$.
\end{theorem}

\begin{proof}
Set $N_6:=\max\{N_4,N_5(N_4)+1\}$ and let $n\ge N_6$.
For $N_4-6\le k\le n-6$, the result follows from Lemma~\ref{Cor:n33-N2-range}.
If $4\le k\le N_4-7$, then $n-1\ge N_5(N_4)$, and Lemma~\ref{Lem:n33-eventual-domination} (with $n_0=N_4$) gives
\[
\lambda_{(n-4,3)}(\Supp_{n-1}(k))\ge\lambda_\eta(\Supp_{n-1}(k))
\]
for every $\eta\in\mathcal P^{\ge3}(n-1)$.
Since $4\le k\le n-6$, Lemma~\ref{Lem:branching-domination-n33} gives the desired strict inequality.
\end{proof}

\section{$\mathcal P^{\ge4}(n)$ on $\Supp_n(I)$}
\label{Sec:remaining-support}

In this section we handle the support sizes $2, 3, n-5,\ldots,n-1$. Our aim is to prove that, for sufficiently large $n$, every set $I$ with $n-1\in I\subseteq\{2,3,\ldots,n-1\}$, and
every $\zeta\in\mathcal{P}^{\ge4}(n)$, we have $\lambda_{(n-3,3)}(\Supp_n(I))>\lambda_\zeta(\Supp_n(I))$.

\subsection{$\mathcal P^{\ge4}(n)$ at support sizes $n-5\le k\le n-1$}
 
\begin{lemma}\label{Cor:rge4-n-c-bound}
There exists a positive integer $N_7$ such that, for every $n\ge N_7$, every $\emptyset \neq J \subseteq\{n-5,n-4,n-3,n-2,n-1\}$, and
every $\zeta\in\mathcal{P}^{\ge4}(n)$, we have
$|\tilde{\lambda}_{\zeta}(\Supp_n(J))|\le \frac{400000}{n^4}$.
\end{lemma}

\begin{proof}
Since $J \neq \emptyset$, it contains $n-c$ for some
$c\in\{1,2,3,4,5\}$. Assume that $n\ge8$. Then $n-c \ge 3$ and so $D_{n-c} \geq (n-c)!/3$ by Lemma~\ref{Lem:derangement-bounds}. Hence
\[
\frac{|\Supp_n(J)|}{n!}
\ge \frac{|\Supp_n(n-c)|}{n!}
=\frac1{c!}\frac{D_{n-c}}{(n-c)!} \ge \frac{1}{3c!} \ge \frac{1}{3 \cdot 5!}.
\]
Thus, by Lemma~\ref{Lem:level-support-average} (see \eqref{Eqn:level-set-normalized}) with $d=4$, for sufficiently large $n$, we have
\[
|\tilde{\lambda}_{\zeta}(\Supp_n(J))| \leq \left(\frac{4\mathrm{e}}{n}\right)^4
\sqrt{\frac{n!}{|\Supp_n(J)|}} \leq \frac{1}{n^4} (4\mathrm{e})^4 
\sqrt{3\cdot5!} < \frac{12^4\cdot19}{n^4} < \frac{400000}{n^4}. \qedhere
\]
\end{proof}

The bound in Lemma \ref{Cor:rge4-n-c-bound} is of order $n^{-4}$ for every
$r(\zeta)\ge 4$. To compare it with the eigenvalue for $(n-3,3)$, we first give a lower bound for $(n-3,3)$ on the support size $n-5$.

\begin{lemma}\label{Thm:n33-normalized-lower-bound}
For every $n\ge13$, $\tilde{\lambda}_{(n-3,3)}(\Supp_n(n-5))\ge n^{-3}$.
\end{lemma}

\begin{proof}
Set $S=\Supp_n(n-5)$ and $k=n-5$. Dividing the eigenvalue formula~\eqref{Eqn:lambda-n-3-3} by $|S|=\binom{n}{k}D_k$ and using identities~\eqref{Eqn:temp-exact-Dk-1} and~\eqref{Eqn:temp-exact-Dk-2}, we obtain that
\begin{align*}
\tilde{\lambda}_{(n-3,3)}(S)
&=\frac{6}{n(n-1)(n-5)D_k}\left(2k(k-1)D_{k-2}+\frac{k(k-1)(k-2)}{3}D_{k-3}\right)\\
&=\frac{6}{n(n-1)(n-5)D_k}
\left(
\frac{7}{3}D_k
-\frac{(-1)^k}{3}(k-1)(k-7)
\right)\\
&=\frac{1}{n(n-1)(n-5)}
\left(
14
-\frac{2(-1)^k(k-1)(k-7)}{D_k}
\right).
\end{align*}
Since $k=n-5\ge8$, by part (c) of Lemma~\ref{Lem:derangement-bounds}, $D_k\ge k^4$ and hence $2(k-1)(k-7)/D_k<2/k^2\le1/32$. Therefore, 
\[
\tilde{\lambda}_{(n-3,3)}(S)
\ge\frac{14-1/32}{n(n-1)(n-5)}
>n^{-3}. \qedhere
\]
\end{proof}

For a nonnegative integer $r$ and integers $n\ge c\ge1$, define
$$
(x)_{\underline0}=1\; \text{ and }\; (x)_{\underline r}=x(x-1)\cdots(x-r+1) 
$$
$$
\Delta_{n,c}:=\sum_{j=0}^{c-1}(-1)^{n-j}(n)_{\underline j}.
$$
Reading the summands in decreasing order of $j$, their signs alternate
and their absolute values strictly decrease. Hence
$|\Delta_{n,c}|\le (n)_{\underline{c-1}}\le n^{c-1}$.
By the inclusion--exclusion principle,
\[
D_n-(n)_{\underline c}D_{n-c}
=n!\sum_{i=n-c+1}^{n}\frac{(-1)^i}{i!}
=\Delta_{n,c}.
\]
Consequently,
\begin{equation}\label{Eqn:derangement-shift}
(n)_{\underline c}D_{n-c}=D_n-\Delta_{n,c}.
\end{equation}
Set
\begin{eqnarray}
p_{(n-3,3)}(n) &=& n(n-1)(n-5), \notag \\ p_{(n-3,2,1)}(n) &=& n(n-2)(n-4), \label{eq:p} \\
p_{(n-3,1,1,1)}(n) &=& (n-1)(n-2)(n-3) \notag
\end{eqnarray}
\begin{equation}
\label{eq:kappa}
\kappa_1=2, \quad \kappa_2=-\frac12, \quad \kappa_3=-\frac23, \quad
\kappa_4=-\frac1{24}.
\end{equation}
For the support sizes $n-4,\ldots,n-1$, we use the following
asymptotic formulas.

\begin{lemma}\label{Lem:P3-n-c-expansion}
For every $n\ge7$, every $\eta\in\{(n-3,3),(n-3,2,1),(n-3,1,1,1)\}$, and every $c \in \{1,2,3,4\}$, we have
\begin{equation}\label{Eqn:P3-n-c-expansion}
\left|p_\eta(n)\lambda_\eta\bigl(\Supp_n(n-c)\bigr)
-\kappa_cD_n\right|\le 6n^6
\end{equation}
\begin{equation}\label{Eqn:n-c-cardinality-expansion}
\left||\Supp_n(n-c)|-\frac{D_n}{c!}\right|\le n^3.
\end{equation}
\end{lemma}

\begin{proof}
By~\eqref{Eqn:derangement-shift},
$|\Supp_n(n-c)|=\binom{n}{c}D_{n-c}
=(n)_{\underline c}D_{n-c}/c!
=(D_n-\Delta_{n,c})/c!$.
Since $1\le c \le 4$ and $|\Delta_{n,c}|\le n^{c-1}$, we get  \eqref{Eqn:n-c-cardinality-expansion} without further effort.

To prove~\eqref{Eqn:P3-n-c-expansion}, substitute $k=n-c$ into \eqref{Eqn:lambda-n-3-3}--\eqref{Eqn:lambda-n-3-1-1-1} and repeatedly use $(n)_{\underline j}D_{n-j}=D_n-\Delta_{n,j}$.
The coefficients of $D_n$ before division by the corresponding
$p_\eta(n)$ are
\[
\begin{array}{c|c}
\eta&\text{coefficient of }D_n\\ \hline
(n-3,3)&\dfrac{c(c-1)(c-5)+3(c-1)+2}{c!}\\[3mm]
(n-3,2,1)&\dfrac{c(c-2)(c-4)-1}{c!}\\[3mm]
(n-3,1,1,1)&\dfrac{(c-1)(c-2)(c-3)-3(c-1)+2}{c!}.
\end{array}
\]
It can be verified that for each $c\in\{1,2,3,4\}$ all three expressions in the second column agree and take the values $\kappa_1,\kappa_2,\kappa_3,\kappa_4$ as given in \eqref{eq:kappa}, respectively. The remaining terms are fixed linear combinations of
$\Delta_{n,c}$, $\Delta_{n,c+2}$ and $\Delta_{n,c+3}$, with polynomial coefficients in $c$. Since $1 \le c \le 4$, we have
$|\Delta_{n,c+j}|\le n^{c+j-1}\le n^6$ for $j\in\{0,2,3\}$. 
More precisely, for $1\le c\le4$, the sums of the absolute
coefficients of the $\Delta$-terms, corresponding to
$(n-3,3)$, $(n-3,2,1)$ and $(n-3,1,1,1)$, respectively,
satisfy
\[
\begin{aligned}
\frac{|c(c-1)(c-5)|+3(c-1)+2}{c!}
&\le\frac{11}{2},\\
\frac{|c(c-2)(c-4)|+1}{c!}
&\le4,\\
\frac{|(c-1)(c-2)(c-3)|+3(c-1)+2}{c!}
&\le\frac52.
\end{aligned}
\]
Since $|\Delta_{n,c}|$, $|\Delta_{n,c+2}|$ and
$|\Delta_{n,c+3}|$ are at most $n^6$, the absolute
remainder in each numerator is at most
$(11/2)n^6<6n^6$, proving~\eqref{Eqn:P3-n-c-expansion}.
\end{proof}

\begin{lemma}\label{Lem:strict-lower-bound-combinations}
There exists a positive integer $N_8$ such that, for every $n\ge N_8$
and every set $I$ with $n-1\in I\subseteq\{n-4,n-3,n-2,n-1\}$, we have
$\tilde{\lambda}_{(n-3,3)}(\Supp_n(I))\ge \frac{1}{3n^3}$.
\end{lemma}

\begin{proof}
With $\kappa_c$ as defined in  \eqref{eq:kappa},
for $I\subseteq\{n-4,n-3,n-2,n-1\}$, set
$\kappa_I:=\sum_{\substack{1\le c\le4\\n-c\in I}}\kappa_c$
and
$\omega_I:=\sum_{\substack{1\le c\le4\\n-c\in I}}\frac1{c!}$.
Since $n-1\in I$, we have
$\kappa_I\ge19/24$ and $\omega_I\le41/24$, and hence $3\kappa_I-\omega_I\ge2/3$.

By Lemma~\ref{Lem:P3-n-c-expansion}, summing over the at most
four support sizes gives errors bounded by $24n^6$ and
$4n^3$ in the eigenvalue numerator and $|\Supp_n(I)|$, respectively.
Hence $3n(n-1)(n-5)\lambda_{(n-3,3)}(\Supp_n(I))-|\Supp_n(I)|
\ge (3\kappa_I-\omega_I)D_n-72n^6-4n^3
\ge \frac23D_n-76n^6 > 0$
for $n\ge13$ as $D_n\ge n!/3\ge120n^6$. Since $n(n-1)(n-5)<n^3$, it follows that
$\tilde{\lambda}_{(n-3,3)}(\Supp_n(I))>1/(3n^3)$. Thus $N_8=13$ suffices.
\end{proof}

\subsection{$\mathcal P^{\ge4}(n)$ at support sizes $k=2,3$}
\label{Sec:support-2-3}

To treat the support sizes $2$ and $3$, we use the Jucys-Murphy
elements (see \eqref{eq:JM}). In the group algebra $\mathbb{C}S_n$, we have
$\sum_{\sigma\in\Supp_n(2)}\sigma=\sum_{t=1}^n X_t$.
Expanding $X_t^2$, the diagonal terms contribute $(t-1)e$.
For $a<b<t$, the two cross-terms $(a,t)(b,t)$ and
$(b,t)(a,t)$ give the two $3$-cycles on $\{a,b,t\}$. Thus each
$3$-cycle occurs exactly once when we sum over $t$, and
\[
\sum_{\sigma\in\Supp_n(3)}\sigma
=
\sum_{t=1}^n X_t^2
-
\binom{n}{2}e.
\]
By~\eqref{Eqn:jucys-murphy-content-action}, for
$T\in\mathrm{Tab}(\zeta)$ and $m\in\{1,2\}$, we have
\[
\left(\sum_{t=1}^n X_t^m\right)w_T
=\sum_{t=1}^n C(T,t)^m w_T
=\left(\sum_{(i,j)\in\zeta}(j-i)^m\right)w_T
=\mathcal{C}_m(\zeta)w_T.
\]
As $\chi_\zeta(e)=\dim\rho_\zeta=|\mathrm{Tab}(\zeta)|$, we obtain
\[
\frac{1}{\chi_\zeta(e)}\Tr\left(
\rho_\zeta\left(\sum_{t=1}^n X_t^m\right)\right)
=\frac{1}{\chi_\zeta(e)}\sum_{T\in\mathrm{Tab}(\zeta)}\mathcal{C}_m(\zeta)
=\mathcal{C}_m(\zeta).
\]
Therefore,
\begin{align}
\lambda_\zeta(\Supp_n(2))
&=
\frac{1}{\chi_\zeta(e)}
\Tr\left(
\rho_\zeta\left(\sum_{t=1}^n X_t\right)\right)
=\mathcal{C}_1(\zeta),\label{Eqn:content-eigen-2}\\
\lambda_\zeta(\Supp_n(3))
&=
\frac{1}{\chi_\zeta(e)}
\Tr\left(
\rho_\zeta\left(
\sum_{t=1}^n X_t^2-\binom{n}{2}e
\right)\right)
=\mathcal{C}_2(\zeta)-\binom{n}{2}.\label{Eqn:content-eigen-3}
\end{align}

\begin{lemma}\label{Lem:minimal-support-domination}
For every integer $n\ge10$,
every nonempty subset $I\subseteq\{2,3\}$, and every partition
$\zeta\in\mathcal{P}^{\ge4}(n)$, we have
$\lambda_{(n-3,3)}(\Supp_n(I)) >\lambda_\zeta(\Supp_n(I))$.
\end{lemma}

\begin{proof}
Assume $n\ge10$. By additivity over disjoint unions of conjugacy
classes, it suffices to establish the desired inequality for
$\Supp_n(2)$ and $\Supp_n(3)$ separately.
Let $\zeta\in\mathcal{P}^{\ge4}(n)$. Then both
its first row and its first column have length at most $n-4$.
By~\eqref{Eqn:content-eigen-2}
and~\eqref{Eqn:content-eigen-3}, this reduces to comparing
$\mathcal{C}_m(\zeta)$ with $\mathcal{C}_m(n-3,3)$ for $m=1,2$.

For the partition $(n-3,3)$, the contents of boxes in the first row are
$0,1,\ldots,n-4$, while those in the second row are $-1,0,1$.
Therefore,
\begin{align}
\mathcal{C}_1(n-3,3)
&=\frac{(n-3)(n-4)}{2}, \label{Eqn:C1-n33}\\
\mathcal{C}_2(n-3,3)
&=\frac{(n-3)(n-4)(2n-7)}{6}+2. \label{Eqn:C2-n33}
\end{align}

By~\eqref{Eqn:content-eigen-2},
$\lambda_\zeta(\Supp_n(2))=\mathcal{C}_1(\zeta)$. If the first row has length less than $n-4$, move a removable
box from the lowest nonempty row to the end of the first row.
The resulting diagram is still a partition, the first row and column
remain of length at most $n-4$, and the moved box has strictly larger
content. Repeating this operation makes the first row have length
$n-4$. Four boxes then remain below it. Moving removable boxes
from rows below the second row to the end of the second row again
increases the content sum and eventually gives $(n-4,4)$. Thus, among
partitions in $\mathcal{P}^{\ge4}(n)$, the quantity $\mathcal{C}_1$ is
maximized at $(n-4,4)$, and
\[
\mathcal{C}_1(\zeta)\le\frac{(n-4)(n-5)}{2}+(-1+0+1+2)
=\frac{(n-4)(n-5)}{2}+2.
\]
Subtracting this bound from~\eqref{Eqn:C1-n33} yields
$\mathcal{C}_1(n-3,3)-\mathcal{C}_1(\zeta)\ge n-6$.
Since $n\ge10$, we obtain
$\lambda_{(n-3,3)}(\Supp_n(2))>
\lambda_\zeta(\Supp_n(2))$.

By~\eqref{Eqn:content-eigen-3},
$\lambda_\zeta(\Supp_n(3))
=\mathcal{C}_2(\zeta)-\binom{n}{2}$, so it remains to bound
$\mathcal{C}_2(\zeta)$. Let $d$ be the number of diagonal boxes
$(i,i)$ in the Young diagram of $\zeta$, and for $1\le i\le d$ set
$a_i:=\zeta_i-i$ and $b_i:=\zeta'_i-i$. Thus, $a_i$ is the number of
boxes in row $i$ strictly to the right of $(i,i)$, while $b_i$ is the
number of boxes in column $i$ strictly below $(i,i)$.
For each $i$, the box $(i,i)$ together with the $a_i$ boxes to its
right and the $b_i$ boxes below it forms a subset of the Young
diagram. These subsets are disjoint and cover all boxes of the
diagram. Hence
\[
n=\sum_{i=1}^d(1+a_i+b_i),
\quad
\sum_{i=1}^d(a_i+b_i)=n-d\le n-1.
\]

For a nonnegative integer $u$, define
$f(u):=\sum_{j=1}^u j^2=u(u+1)(2u+1)/6$, with $f(0):=0$.
For the boxes to the right of $(i,i)$, the contents are
$1,2,\ldots,a_i$, while for those below $(i,i)$ they are
$-1,-2,\ldots,-b_i$. Therefore, their squared contents contribute
$f(a_i)+f(b_i)$. Since the diagonal box has content $0$, we obtain
$\mathcal{C}_2(\zeta)=\sum_{i=1}^d\bigl(f(a_i)+f(b_i)\bigr)$.

By the assumptions on $\zeta$, every $a_i$ and $b_i$ is at most
$B:=n-5$. Since $n\ge10$, we have $B\ge5$ and
$n-1=B+4<2B$. Let
$U:=\sum_{i=1}^d(a_i+b_i)\le B+4$. We regard
$a_1,b_1,a_2,b_2,\ldots,a_d,b_d$ as a vector of nonnegative integer
coordinates and maximize
$\sum_i(f(a_i)+f(b_i))$ with fixed total sum $U$. If $0<u\le v<B$,
then $f(u-1)+f(v+1)-f(u)-f(v)=(v+1)^2-u^2>0$.
Thus, whenever two coordinates have values $u\le v<B$, replacing
these values by $u-1$ and $v+1$ preserves the total sum and strictly
increases the objective function. Therefore, in a maximizing
configuration, two positive coordinates cannot both be smaller than
$B$.
Hence, at most one positive coordinate is smaller than $B$. Since every
positive coordinate is at most $B$ and
$U\le B+4<2B$, a maximizing configuration has at most two positive
coordinates. Therefore, the maximum is attained at
$(U,0,\ldots,0)$ when $U\le B$, and at
$(B,U-B,0,\ldots,0)$ when $B<U\le B+4$. In both cases,
\[
\mathcal{C}_2(\zeta)
\le f(B)+f(4)
=f(n-5)+f(4).
\]
Equality is attained for $\zeta=(n-4,1,1,1,1)$, for which
$d=1$, $a_1=n-5$, and $b_1=4$.
Consequently,
\[
\mathcal{C}_2(\zeta)
\le\frac{(n-4)(n-5)(2n-9)}{6}+(1+4+9+16)
=\frac{(n-4)(n-5)(2n-9)}{6}+30.
\]
Together with~\eqref{Eqn:C2-n33}, this gives
\[
\mathcal{C}_2(n-3,3)-\mathcal{C}_2(\zeta)
\ge
(n-4)^2-28.
\]
The right-hand side is at least $8$ for $n\ge10$. Hence
$\lambda_{(n-3,3)}(\Supp_n(3))>
\lambda_\zeta(\Supp_n(3))$.
\end{proof}

\subsection{Reducing to $\lambda_{(n-3,3)}$ for $\mathcal{P}^{\ge4}(n)$ on $\Supp_n(I)$}

We now combine the preceding estimates to obtain the comparison for all support sizes.

\begin{theorem}\label{Thm:n33-full-support-domination}
There exists a positive integer $N_9$ such that, for every $n\ge N_9$,
every set $I$ with $n-1\in I\subseteq\{2,3,\ldots,n-1\}$, and
every $\zeta\in\mathcal{P}^{\ge4}(n)$, we have
$\lambda_{(n-3,3)}(\Supp_n(I))>\lambda_\zeta(\Supp_n(I))$.
\end{theorem}

\begin{proof}
Let $N_6,N_7,N_8$ be the thresholds from
Theorem~\ref{Thm:n33-intermediate-support-domination},
Lemma~\ref{Cor:rge4-n-c-bound}, and
Lemma~\ref{Lem:strict-lower-bound-combinations}, respectively.
Choose $N_9\ge\max\{13,N_6,N_7,N_8\}$ large enough such that
$400000/n^4<1/(3n^3)$ for every $n\ge N_9$. Set
$I_0:=I\cap\{2,3\}$, $I_1:=I\cap\{4,5,\ldots,n-6\}$, and
$I_2:=I\cap\{n-4,n-3,n-2,n-1\}$. Since $n-1\in I$, the set $I_2$ is
nonempty.
If $I_0$ is nonempty, Lemma~\ref{Lem:minimal-support-domination} gives
$\lambda_{(n-3,3)}(\Supp_n(I_0))>
\lambda_\zeta(\Supp_n(I_0))$. For every $k\in I_1$,
Theorem~\ref{Thm:n33-intermediate-support-domination} gives
$\lambda_{(n-3,3)}(\Supp_n(k))\ge
\lambda_\zeta(\Supp_n(k))$.
If $n-5\in I$, then Lemmas~\ref{Thm:n33-normalized-lower-bound} and \ref{Cor:rge4-n-c-bound} give
$\tilde{\lambda}_{(n-3,3)}(\Supp_n(n-5))\ge n^{-3}>
400000/n^4\ge|\tilde{\lambda}_\zeta(\Supp_n(n-5))|$.
For $I_2$, Lemmas~\ref{Lem:strict-lower-bound-combinations} and \ref{Cor:rge4-n-c-bound} give
$\tilde{\lambda}_{(n-3,3)}(\Supp_n(I_2))\ge1/(3n^3)>
400000/n^4\ge|\tilde{\lambda}_\zeta(\Supp_n(I_2))|$.

Multiplying the normalized inequalities by the corresponding
cardinalities and adding over the disjoint sets gives
$\lambda_{(n-3,3)}(\Supp_n(I))>\lambda_\zeta(\Supp_n(I))$.
\end{proof}

\section{$\mathcal P^1(n)\cup\mathcal P^2(n)\cup\mathcal P^3(n)$ on $\Supp_n(I)$}
\label{Sec:remaining-partitions} 

Theorem~\ref{Thm:n33-full-support-domination} proves the required
inequality for every partition in $\mathcal{P}^{\ge4}(n)$. It remains
to examine the partitions with one, two, or three boxes outside the
first row or first column. For each of these three values
of $r$, only finitely many shapes occur up to conjugation, so they can
be treated explicitly. We will see that for sufficiently large $n$ and every $I$ with $n-1\in I\subseteq\{2,3,\ldots,n-1\}$, the second largest eigenvalue of $\mathrm{Cay}(S_n,\Supp_n(I))$ is either $\lambda_{(n-1,1)}(\Supp_n(I))$ or $\lambda_{(n-3,3)}(\Supp_n(I))$, or both of them.

\subsection{Reducing to $\lambda_{(n-1,1)}$ and $\lambda_{(n-3,3)}$ for $\mathcal P^1(n)\cup\mathcal P^2(n)$}

For $n\ge5$,
$\mathcal{P}^{1}(n)=\{(n-1,1),(n-1,1)'\}$, whereas
$\mathcal{P}^{2}(n)
=\{(n-2,2),(n-2,1,1),(n-2,2)',(n-2,1,1)'\}$.

\begin{lemma}\label{Lem:low-r12-principal-domination}
There exists a positive integer $N_{10}$ such that, for every $n\ge N_{10}$,
every set $I$ with $n-1\in I\subseteq\{2,3,\ldots,n-1\}$, and
every $\zeta\in\{(n-1,1)',(n-2,2),(n-2,1,1)\}$, we have
$\lambda_{(n-1,1)}(\Supp_n(I))\ge\lambda_\zeta(\Supp_n(I))$.
The inequality is strict for $\zeta\in\{(n-2,2),(n-2,1,1)\}$.
\end{lemma}

\begin{proof}
Let $N_2$ be the threshold from Lemma~\ref{Lem:PPmax}
and set $N_{10}:=\max\{N_2,5\}$, so that
$D_{n-1}>n-2$ for every $n\ge N_{10}$.
Put $I_0:=I\cap\{2,\ldots,n-2\}$.
Since $c_1(\sigma)=n-k\ge2$ for every $k\in I_0$
and $\sigma\in\Supp_n(k)$,
Lemma~\ref{Lem:PPmax} gives
\[
\sum_{k\in I_0}\lambda_\zeta(\Supp_n(k))
\le\sum_{k\in I_0}\lambda_{(n-1,1)}(\Supp_n(k))
\]
for every $\zeta\in\{(n-1,1)',(n-2,2),(n-2,1,1)\}$,
where both sums are zero if $I_0$ is empty.

It remains to consider $\Supp_n(n-1)$.
By Table~\ref{Ntn:Dimensions-and-characters} and
Lemma~\ref{Lem:2.1}, we have
$\lambda_{(n-1,1)}\bigl(\Supp_n(n-1)\bigr)
=\lambda_{(n-1,1)'}\bigl(\Supp_n(n-1)\bigr)=0$.
Moreover, by~\eqref{Eqn:full-22-layer}
and~\eqref{Eqn:temp-exact-Dk-1},
\[
\lambda_{(n-2,2)}\bigl(\Supp_n(n-1)\bigr)
=-\frac{D_{n-1}+(-1)^n(n-2)}{n-3}<0,
\]
since $D_{n-1}>n-2$ for $n\ge N_{10}$.
Finally, as $c_1(\sigma)=1$ for every
$\sigma\in\Supp_n(n-1)$, the character polynomial gives
$\chi_{(n-2,1,1)}(\sigma)=-c_2(\sigma)\le0$.
Thus, by Lemma~\ref{Lem:basic-restricted-support-sums} and Table~\ref{Ntn:Dimensions-and-characters}, we have
$\lambda_{(n-2,1,1)}\bigl(\Supp_n(n-1)\bigr)=-nD_{n-3}<0$.
Adding these contributions to the inequalities for $I_0$
proves the result, with strict inequality for
$\zeta\in\{(n-2,2),(n-2,1,1)\}$.
\end{proof}

To compare $(n-3,3)$ with $(n-2,2)'$ and
$(n-2,1,1)'$, we need the following lower bound.

\begin{lemma}\label{Lem:n33-global-factorial-lower-bound}
There exists a positive integer $N_{11}$ such that, for every $n\ge N_{11}$
and every set $I$ with $n-1\in I\subseteq\{2,3,\ldots,n-1\}$, we have
$\lambda_{(n-3,3)}(\Supp_n(I))
\ge\frac{D_{n-1}}{3n^{2}}$.
\end{lemma}

\begin{proof}
Let $N_8$ be the threshold from Lemma~\ref{Lem:strict-lower-bound-combinations}.
Take $N_{11}:=\max\{N_8,8\}$ and set $I_1:=I\cap\{n-4,n-3,n-2,n-1\}$. Since $n-1\in I_1$,
Lemma~\ref{Lem:strict-lower-bound-combinations} gives $\tilde{\lambda}_{(n-3,3)}(\Supp_n(I_1))\ge1/(3n^3)$.
Moreover, $|\Supp_n(I_1)|\ge|\Supp_n(n-1)|=nD_{n-1}$. Consequently,
$\lambda_{(n-3,3)}\bigl(\Supp_n(I_1)\bigr)
\ge\frac{1}{3}D_{n-1}n^{-2}$.

We now verify that every support size in $I\setminus I_1$ contributes a
nonnegative eigenvalue. For support size $2$,
equations~\eqref{Eqn:content-eigen-2} and~\eqref{Eqn:C1-n33} give
$\lambda_{(n-3,3)}(\Supp_n(2))=(n-3)(n-4)/2>0$.
For support size $3$, equations~\eqref{Eqn:content-eigen-3}
and~\eqref{Eqn:C2-n33} give
$\lambda_{(n-3,3)}(\Supp_n(3))>0$ for $n\ge8$.
Finally, for $4\le k\le n-5$, the exact formula
in~\eqref{Eqn:lambda-n-3-3} gives
$\lambda_{(n-3,3)}(\Supp_n(k))>0$.
Every contribution from $I\setminus I_1$ is therefore nonnegative.
Combining this with
$\lambda_{(n-3,3)}(\Supp_n(I_1))
\ge D_{n-1}/(3n^{2})$ proves
$\lambda_{(n-3,3)}(\Supp_n(I))
\ge D_{n-1}/(3n^{2})$.
\end{proof}

\begin{lemma}\label{Lem:r2-conjugate-domination}
There exists a positive integer $N_{12}$ such that, for every $n\ge N_{12}$,
every set $I$ with $n-1\in I\subseteq\{2,3,\ldots,n-1\}$, and
every $\zeta\in\{(n-2,2)',(n-2,1,1)'\}$, we have
$\lambda_{(n-3,3)}(\Supp_n(I))>\lambda_\zeta(\Supp_n(I))$.
\end{lemma}

\begin{proof}
Let $N_{11}$ be the threshold from
Lemma~\ref{Lem:n33-global-factorial-lower-bound}.
Since $D_{n-1}/(n-1)!\to\mathrm e^{-1}$, choose
$N_{12}\ge\max\{N_{11},4\}$ such that
$10n2^n<D_{n-1}/(3n^2)$ for every $n\ge N_{12}$.

For $2\le k\le n-1$, equation~\eqref{Eqn:lambda-n-2-2-conj}
gives
\[
|\lambda_{(n-2,2)'}(\Supp_n(k))|
\le n\binom{n}{k}.
\]
Similarly, by~\eqref{Eqn:lambda-n-2-1-1-conj} and the fact that 
$-n^2+2nk-2k^2+3n-2=3n-2-(n-k)^2-k^2$
has absolute value at most $7n^2$ while
$(k-1)/((n-1)(n-2))\le1/(n-1)$, we have
\[
|\lambda_{(n-2,1,1)'}(\Supp_n(k))|
\le\frac{7n^2}{n-1}\binom{n}{k}
\le10n\binom{n}{k}.
\]
Consequently, for either partition $\zeta$ in the statement,
\[
|\lambda_\zeta(\Supp_n(I))|
\le10n\sum_{k\in I}\binom{n}{k}\le10n2^n.
\]
On the other hand,
Lemma~\ref{Lem:n33-global-factorial-lower-bound} gives
$\lambda_{(n-3,3)}(\Supp_n(I))
\ge D_{n-1}/(3n^2)$. Therefore,
\[
\lambda_\zeta(\Supp_n(I))
\le|\lambda_\zeta(\Supp_n(I))|
\le10n2^n
<\frac{D_{n-1}}{3n^2}
\le\lambda_{(n-3,3)}(\Supp_n(I)),
\]
as required.
\end{proof}

\subsection{Reducing to $\lambda_{(n-3,3)}$ for $\mathcal P^{3}(n)$}

For $n \ge 7$, we have 
$$
\mathcal{P}^3(n) = \{(n-3,3),(n-3,2,1),(n-3,1,1,1),(n-3,3)',(n-3,2,1)',(n-3,1,1,1)'\}.
$$

\begin{lemma}\label{Lem:P3-support-set-comparison}
There exists a positive integer $N_{13}$ such that, for every
$n\ge N_{13}$, every set $I$ with
$n-1\in I\subseteq\{2,3,n-4,n-3,n-2,n-1\}$,
and every $\zeta\in\mathcal{P}^3(n)\setminus\{(n-3,3)\}$, we have
$\lambda_{(n-3,3)}(\Supp_n(I))
>\lambda_\zeta(\Supp_n(I))$.
\end{lemma}

\begin{proof}
Assume $n\ge15$. Set $S=\Supp_n(I)$.
Write $I_1:=I\cap\{n-4,n-3,n-2,n-1\}$ and $I_0:=I\cap\{2,3\}$.
Let $\kappa_c$ $(1\le c\le4)$ be as defined in \eqref{eq:kappa} and set $\kappa_{I_1}:=\sum_{\substack{1\le c\le4\\n-c\in I_1}}\kappa_c$. Since $n-1\in I_1$, we have $\kappa_{I_1}\ge2-1/2-2/3-1/24=19/24$. For $\eta\in\{(n-3,3),(n-3,2,1),(n-3,1,1,1)\}$, let $p_\eta(n)$ be as defined in \eqref{eq:p}. It is easily seen that 
\begin{equation}
\label{eq:pminus}
\frac1{p_{(n-3,3)}(n)}-\frac1{p_{(n-3,2,1)}(n)} > \frac{3}{n^5},\quad 
\frac1{p_{(n-3,3)}(n)}-\frac1{p_{(n-3,1,1,1)}(n)} > \frac{3}{n^5}.
\end{equation}
Moreover, since $n \ge 15$, we have $p_\nu(n)\ge n^3/2$ for $\nu \in \{(n-3,3),(n-3,2,1),(n-3,1,1,1)\}$. Hence, by~\eqref{Eqn:P3-n-c-expansion}, for every
$k=n-c\in I_1$,
\[
\left|\lambda_\nu(\Supp_n(k))
-\frac{\kappa_cD_n}{p_\nu(n)}\right|
\le\frac{6n^6}{p_\nu(n)}
\le12n^3.
\]
Summing over $I_1$ and using $|I_1|\le4$, we obtain
\[
\left|\sum_{k\in I_1}\lambda_\nu(\Supp_n(k))
-\frac{\kappa_{I_1}D_n}{p_\nu(n)}\right|
\le12|I_1|n^3\le48n^3.
\]
This together with \eqref{eq:pminus} and $\kappa_{I_1}\ge19/24$ implies that, for
$\eta\in\{(n-3,2,1),(n-3,1,1,1)\}$,
\begin{equation}
\begin{aligned}
\sum_{k\in I_1}\left(
\lambda_{(n-3,3)}(\Supp_n(k))-\lambda_\eta(\Supp_n(k))
\right) 
& \ge \left(\frac{\kappa_{I_1}D_n}{p_{(n-3,3)}(n)}-48n^3\right)
-\left(\frac{\kappa_{I_1}D_n}{p_\eta(n)}+48n^3\right) \\
& = 
\kappa_{I_1}D_n\left(
\frac1{p_{(n-3,3)}(n)}-\frac1{p_\eta(n)}
\right)-96n^3 \\
& \ge \frac{19}{8}\frac{D_n}{n^5}-96n^3. \label{Eqn:P3-I0-error-bound}
\end{aligned}
\end{equation}
Since $|\lambda_\zeta(\Supp_n(k))|\le|\Supp_n(k)|$
for every irreducible representation $\zeta$, and since
$|\Supp_n(2)|=\binom{n}{2}$ and
$|\Supp_n(3)|=2\binom{n}{3}$,
we have, for every $I_0\subseteq\{2,3\}$,
$$
\left|\sum_{k\in I_0}\left(
\lambda_{(n-3,3)}(\Supp_n(k))-\lambda_\eta(\Supp_n(k))
\right)\right|
\le2\sum_{k\in I_0}|\Supp_n(k)|
\le2\binom{n}{2}+4\binom{n}{3}
\le2n^3.
$$
Combining this with~\eqref{Eqn:P3-I0-error-bound},
for $\eta\in\{(n-3,2,1),(n-3,1,1,1)\}$, we have
$$
\lambda_{(n-3,3)}(S)
-\lambda_\eta(S)
\ge\frac{19}{8}\frac{D_n}{n^5}-98n^3 
\ge\left(\frac{19}{8}\cdot48-98\right)n^3
=16n^3>0,
$$
since Lemma~\ref{Lem:derangement-bounds} gives
$D_n\ge n!/3\ge48n^8$ for $n\ge15$.

It remains to consider $\zeta'\in\{(n-3,3)',(n-3,2,1)',(n-3,1,1,1)'\}$. By~\eqref{Eqn:P3-n-c-expansion},
$|I_1|\le4$, and $p_{(n-3,3)}(n)\ge n^3/2$ as $n\ge15$.
Since $|\lambda_{(n-3,3)}(\Supp_n(I_0))|
\le|\Supp_n(I_0)|\le n^3$ and $D_n\ge n!/3\ge48n^8$ (as $n\ge15$), we obtain
\begin{equation}
\label{Eqn:P3-n33-lower}
\lambda_{(n-3,3)}(S) \ge \frac{\kappa_{I_1}D_n-24n^6}
{n(n-1)(n-5)}-n^3 \ge \frac{19\cdot 48n^8}{24n(n-1)(n-5)}-49n^3 > 38n^5-49n^3 > 25n^5.
\end{equation}
For $k=n-c$ with $1\le c\le4$, equations
\eqref{Eqn:lambda-n-3-3-conj},
\eqref{Eqn:lambda-n-3-2-1-conj}, and
\eqref{Eqn:lambda-n-3-1-1-1-conj} give
\[
|\lambda_{\zeta'}(\Supp_n(n-c))| \le \frac{(k-1)\binom{n}{c}}{n^3/2}
(12+9n^2+2n^3) \le 6n\binom{n}{c} \le 6n^5
\]
as $n\ge15$. Combining this with $|\lambda_{\zeta'}(\Supp_n(I_0))| \le |\Supp_n(I_0)| \le n^3$ and \eqref{Eqn:P3-n33-lower}, we obtain that $|\lambda_{\zeta'}(S)| \le 4 \cdot 6n^5+n^3\le25n^5 < \lambda_{(n-3,3)}(S)$. This proves the lemma with $N_{13}=15$.
\end{proof}

Lemma~\ref{Lem:P3-support-set-comparison} dealt with the support sizes
$2,3,n-4,n-3,n-2,n-1$, and Lemmas~\ref{Lem:dominance-principal-partitions} and~\ref{Lem:k_ge_4_dominance} treated the intermediate support sizes $4\le k\le n-5$. Together we obtain the required inequality for $\mathcal{P}^{3}(n)$.

\begin{theorem}\label{Cor:P3-global-domination}
There exists a positive integer $N_{14}$ such that, for every $n\ge N_{14}$,
every set $I$ with $n-1\in I\subseteq\{2,3,\ldots,n-1\}$, and
every $\zeta\in\mathcal{P}^{3}(n)\setminus\{(n-3,3)\}$, we have
$\lambda_{(n-3,3)}(\Supp_n(I))>\lambda_\zeta(\Supp_n(I))$.
\end{theorem}

\begin{proof}
Set $N_{14}:=\max\{N_{13},13\}$, and let $n\ge N_{14}$.
Write $I_0:=I\cap\{2,3,n-4,n-3,n-2,n-1\}$ and
$I_1:=I\cap\{4,5,\ldots,n-5\}$. Then $I$ equals the disjoint union
$I_0 \sqcup I_1$ and $n-1\in I_0$. For every
$\zeta\in\mathcal{P}^3(n)\setminus\{(n-3,3)\}$,
Lemma~\ref{Lem:P3-support-set-comparison} gives
$\lambda_{(n-3,3)}(\Supp_n(I_0))
>\lambda_\zeta(\Supp_n(I_0))$.
For each $k\in I_1$ and every
$\zeta\in\mathcal{P}^3(n)\setminus\{(n-3,3)\}$,
Lemmas~\ref{Lem:dominance-principal-partitions}
and~\ref{Lem:k_ge_4_dominance} together give
$\lambda_{(n-3,3)}(\Supp_n(k))
\ge\lambda_\zeta(\Supp_n(k))$.
Adding over the disjoint union
$I=I_0 \sqcup I_1$ gives $\lambda_{(n-3,3)}(\Supp_n(I))>\lambda_\zeta(\Supp_n(I))$.
\end{proof}

\subsection{Reducing to $\lambda_{(n-1,1)}$ and $\lambda_{(n-3,3)}$ for all partitions of $n$}

\begin{theorem}\label{Cor:aldous-two-candidate}
There exists a positive integer $N_{15}$ such that, for every $n\ge N_{15}$ and every set $I$ with $n-1\in I\subseteq\{2,3,\ldots,n-1\}$, the second
largest eigenvalue of $\mathrm{Cay}(S_n,\Supp_n(I))$ is $\max\left\{\lambda_{(n-1,1)}(\Supp_n(I)),
\lambda_{(n-3,3)}(\Supp_n(I))\right\}$.
This eigenvalue is attained only by one or both of
$\rho_{(n-1,1)}$ and $\rho_{(n-3,3)}$.
Consequently, the graph has the Aldous property if and only if
$\lambda_{(n-1,1)}(\Supp_n(I))
\ge\lambda_{(n-3,3)}(\Supp_n(I))$.
\end{theorem}

\begin{proof}
As mentioned in the introduction, for $n \ge 5$, $\mathrm{Cay}(S_n,\Supp_n(I))$ is connected and so its strictly second largest eigenvalue is the same as its second largest eigenvalue. Let $N_9,N_{10},N_{11},N_{12},N_{14}$ be the thresholds in
Theorem~\ref{Thm:n33-full-support-domination},
Lemma~\ref{Lem:low-r12-principal-domination},
Lemma~\ref{Lem:n33-global-factorial-lower-bound},
Lemma~\ref{Lem:r2-conjugate-domination}, and
Theorem~\ref{Cor:P3-global-domination}, respectively. Choose 
$N_{15}\ge\max\{N_9,N_{10},N_{11},N_{12},N_{14},6\}$ large enough such that
$n2^n<D_{n-1}/(3n^2)$ for every $n\ge N_{15}$. By the third identity in Lemma~\ref{Lem:basic-restricted-support-sums},
\[
\left|\lambda_{(1^n)}(\Supp_n(I))\right|
\le\sum_{k\in I}\binom{n}{k}(k-1)\le n2^n.
\]
By Table~\ref{Ntn:Dimensions-and-characters},
Lemma~\ref{Lem:2.1} and the third identity in
Lemma~\ref{Lem:basic-restricted-support-sums}, for $2\le k\le n-1$ we have
$\lambda_{(n-1,1)'}(\Supp_n(k))
=\frac{n-k-1}{n-1}\binom{n}{k}(-1)^{k-1}(k-1)$.
Since $0\le(n-k-1)/(n-1)\le1$, we have $|\lambda_{(n-1,1)'}(\Supp_n(I))|\le n2^n$.
On the other hand, Lemma~\ref{Lem:n33-global-factorial-lower-bound}
gives
\[
\lambda_{(n-3,3)}(\Supp_n(I))
\ge \frac{D_{n-1}}{3n^2}>n2^n.
\]
Hence $\lambda_{(n-3,3)}(\Supp_n(I))>\lambda_\zeta(\Supp_n(I))$ for every $\zeta\in\{(1^n),(n-1,1)'\}$.

It remains to consider a partition
$\zeta\notin\{(n),(1^n),(n-1,1),(n-1,1)',(n-3,3)\}$. If $r(\zeta)\ge3$, then $\lambda_\zeta(\Supp_n(I))<\lambda_{(n-3,3)}(\Supp_n(I))$ by Theorems~\ref{Thm:n33-full-support-domination} and~\ref{Cor:P3-global-domination}. If $r(\zeta)=2$, then by Lemma~\ref{Lem:low-r12-principal-domination}, $\lambda_\zeta(\Supp_n(I))<\lambda_{(n-1,1)}(\Supp_n(I))$ for $\zeta\in\{(n-2,2),(n-2,1,1)\}$, while by Lemma~\ref{Lem:r2-conjugate-domination}, $\lambda_\zeta(\Supp_n(I))<\lambda_{(n-3,3)}(\Supp_n(I))$ for $\zeta\in\{(n-2,2)',(n-2,1,1)'\}$.
Thus the largest nontrivial eigenvalue is
$\max\{\lambda_{(n-1,1)}(\Supp_n(I)),
\lambda_{(n-3,3)}(\Supp_n(I))\}$, as claimed. By the strict inequalities above, this eigenvalue is attained only by one or both of $\rho_{(n-1,1)}$ and $\rho_{(n-3,3)}$.
\end{proof}

\section{$\lambda_{(n-1,1)}$ versus $\lambda_{(n-3,3)}$, and proof of Theorem~\ref{Thm:main-aldous-threshold}}
\label{Sec:final-comparison}

In this section we compare the eigenvalues attained by $\rho_{(n-1,1)}$ and $\rho_{(n-3,3)}$ and complete the proof of Theorem~\ref{Thm:main-aldous-threshold}. Recall that $M(I):=\max\bigl(I\setminus\{n-1\}\bigr)$ for $\{n-1\}\subsetneq I\subseteq\{2,3,\ldots,n-1\}$ and (see \eqref{eq:qx})
\begin{equation}\label{Eqn:q-equivalent-forms}
q(c)=c^3-6c^2+8c-1=c(c-1)(c-5)+3(c-1)+2.
\end{equation}
Recall also that, for $n\ge6$, $t_n$ is the unique positive integer such that
\begin{equation}\label{Eqn:tn-factorial-threshold}
(t_n-1)!\le\frac{n(n-5)}{2}<t_n!.
\end{equation}
Define  
\begin{equation}\label{eq:hnc}
h_n(c):=\frac{n(n-5)(c-1)-q(c)}{c!}\ \text{ for }\ 1\le c\le n-2
\end{equation}
\begin{equation}
	\label{Eqn:Psi-direct-definition}
\Psi_n(I):=\sum_{k\in I}h_n(n-k).
\end{equation}

\subsection{Approximating the difference $\lambda_{(n-1,1)}-\lambda_{(n-3,3)}$}
 
\begin{lemma}\label{Lem:uniform-final-comparison}
For every fixed $A>0$, there exists a positive integer $N_{16}(A)$,
independent of $I$, such that, for every $n\ge N_{16}(A)$ and every set $I$ with
$\{n-1\}\subsetneq I\subseteq\{2,3,\ldots,n-1\}$,
\[
\left|\frac{n(n-1)(n-5)}{D_n}
\left(\lambda_{(n-1,1)}(\Supp_n(I))
-\lambda_{(n-3,3)}(\Supp_n(I))\right)
\!-\Psi_n(I)\right|
\le \frac{30}{n^{A}}.
\]
\end{lemma}

\begin{proof}
Write $a_i:=D_i/i!=\sum_{\ell=0}^i(-1)^\ell/\ell!$ for integers
$i\ge0$, and set $a_{-1}:=0$.
By the alternating-series estimate, for every $i\ge0$,
\begin{equation}\label{Eqn:aj-exp-error}
|a_i-\mathrm e^{-1}|\le\frac{1}{(i+1)!}.
\end{equation}
The alternating-series bounds also give $a_i\ge1/3$
for every $i\ge2$, and hence $a_i^{-1}\le3$.

For $1\le c\le n-3$, using~\eqref{Eqn:lambda-n-1-1} and
\eqref{Eqn:lambda-n-3-3}, we obtain
\begin{align}
\frac{n(n-1)(n-5)}{D_n}
\lambda_{(n-1,1)}(\Supp_n(n-c))
&=\frac{n(n-5)(c-1)}{c!}\frac{a_{n-c}}{a_n},
\label{Eqn:scaled-lambda-n-1-1}\\[1ex]
\frac{n(n-1)(n-5)}{D_n}
\lambda_{(n-3,3)}(\Supp_n(n-c))
&=\frac{1}{c!a_n}
\Bigl(c(c-1)(c-5)a_{n-c} \notag\\
& \quad +3(c-1)a_{n-c-2}+2a_{n-c-3}\Bigr).
\label{Eqn:scaled-lambda-n-3-3}
\end{align}
Note that
$a_2=1/2$, $a_0=1$, $a_{-1}=0$, and
\[
(n-2)(n-3)(n-7)a_2+3(n-3)a_0+2a_{-1}
=\frac{(n-3)(n-4)(n-5)}2.
\]
Also, for $c=n-2$, equations~\eqref{Eqn:lambda-n-1-1},
\eqref{Eqn:content-eigen-2}, and~\eqref{Eqn:C1-n33} give
\[
\lambda_{(n-1,1)}(\Supp_n(2))=\frac{n(n-3)}2,
\quad
\lambda_{(n-3,3)}(\Supp_n(2))=\frac{(n-3)(n-4)}2.
\]
Using these one can verify that \eqref{Eqn:scaled-lambda-n-1-1}
and~\eqref{Eqn:scaled-lambda-n-3-3} also hold when $c=n-2$. Thus, for $1\le c\le n-2$, define
\begin{equation}\label{Eqn:Gnc-def}
\begin{aligned}
G_n(c)&=
\frac{n(n-1)(n-5)}{D_n}\Bigl(
\lambda_{(n-1,1)}(\Supp_n(n-c))
-\lambda_{(n-3,3)}(\Supp_n(n-c))\Bigr)\\
&=\frac{1}{c!a_n}\Bigl(
(n(n-5)(c-1)-c(c-1)(c-5))a_{n-c}
-3(c-1)a_{n-c-2}-2a_{n-c-3}\Bigr).
\end{aligned}
\end{equation}
By \eqref{Eqn:q-equivalent-forms} and \eqref{eq:hnc}, we have
\begin{equation}\label{Eqn:Gnc-hnc-difference}
	\begin{aligned}
		G_n(c)-h_n(c)
		&=\frac1{c!}\Biggl(
		\bigl(n(n-5)(c-1)-c(c-1)(c-5)\bigr)
		\left(\frac{a_{n-c}}{a_n}-1\right)\\
		&\quad-3(c-1)\left(\frac{a_{n-c-2}}{a_n}-1\right)
		-2\left(\frac{a_{n-c-3}}{a_n}-1\right)\Biggr).
	\end{aligned}
\end{equation}

Suppose first that $1\le c\le n/2$. Then $c\le n-3$ for $n\ge6$, and $n-c-3\ge n/2-3$. For each $j\in\{0,2,3\}$, we have
$n-c-j+1\ge\lfloor n/2\rfloor-2\ge1$ for $n\ge6$.
By~\eqref{Eqn:aj-exp-error} and $a_n^{-1}\le3$,
\begin{equation}\label{Eqn:small-c-ratio-bound}
\begin{aligned}
\left|\frac{a_{n-c-j}}{a_n}-1\right|
&=\frac{|a_{n-c-j}-a_n|}{a_n} \\
&\le 3\Bigl(|a_{n-c-j}-\mathrm e^{-1}|
+|a_n-\mathrm e^{-1}|\Bigr)\\
&\le3\left(\frac{1}{(n-c-j+1)!}
+\frac{1}{(n+1)!}\right)\\
&\le\frac{6}{(\lfloor n/2\rfloor-2)!}.
\end{aligned}
\end{equation}
Since $n(n-5)(c-1)-c(c-1)(c-5) = (c-1)(n-c)(n+c-5)\ge0$ and $n-c\ge3$, inside the outer parentheses in~\eqref{Eqn:Gnc-hnc-difference} the sum of the absolute values of the three coefficients is $(c-1)(n-c)(n+c-5)+3(c-1)+2=(c-1)\bigl(n^2-c^2-5(n-c)+3\bigr)+2
\le(c-1)n^2+2\le cn^2\le\frac{n^3}{2}$. Using this and \eqref{Eqn:small-c-ratio-bound}, for $j\in\{0,2,3\}$, we have
\begin{equation}
\label{eq:Gnc}
|G_n(c)-h_n(c)| \le \frac{3n^3}{c!(\lfloor n/2\rfloor-2)!}.
\end{equation}
Since $A > 0$ is fixed, we have $n^{A+3}/(\lfloor n/2\rfloor-2)!\to0$. So we can choose $N_{16}(A)\ge6$ such that $n^{A+3}\le(\lfloor n/2\rfloor-2)!$ for every $n\ge N_{16}(A)$.
Summing \eqref{eq:Gnc} over $1\le c\le n/2$ and using $\sum_{c\ge1}1/c!=\mathrm e-1$, we obtain that, for $n\ge N_{16}(A)$,
\begin{equation}\label{Eqn:small-c-uniform-error}
\sum_{1\le c\le n/2}|G_n(c)-h_n(c)|
\le\frac{3(\mathrm e-1)n^3}{(\lfloor n/2\rfloor-2)!}
\le \frac{3(\mathrm e-1)}{n^A}
\le\frac{6}{n^A}.
\end{equation}

Now suppose $n/2<c\le n-2$. Since $0\le a_i\le1$ for every integer $i\ge-1$ and
$a_n^{-1}\le3$, the definitions of $G_n(c)$ and $h_n(c)$ give
\[
\begin{aligned}
|G_n(c)|
&\le\frac{3}{c!}\Bigl(
n(n-5)(c-1)+c(c-1)|c-5|+3(c-1)+2\Bigr),\\
|h_n(c)|
&\le\frac{1}{c!}\Bigl(
n(n-5)(c-1)+c(c-1)|c-5|+3(c-1)+2\Bigr).
\end{aligned}
\]
It follows that
\[
\begin{aligned}
|G_n(c)|+|h_n(c)|
&\le\frac{4}{c!}\bigl(2n^3+3n+2\bigr)
\le\frac{12n^3}{c!}.
\end{aligned}
\]
By the triangle inequality and
$\sum_{c=\lfloor n/2\rfloor+1}^{\infty}1/c!\le
2/(\lfloor n/2\rfloor+1)!$, summing over
$n/2<c\le n-2$ yields
\begin{equation}\label{Eqn:large-c-uniform-error}
\sum_{n/2<c\le n-2}|G_n(c)-h_n(c)|
\le\frac{24n^3}{(\lfloor n/2\rfloor+1)!}
\le\frac{24n^3}{(\lfloor n/2\rfloor-2)!}
\le\frac{24}{n^A}.
\end{equation}

For every $\{n-1\}\subsetneq I\subseteq\{2,3,\ldots,n-1\}$ and every
$n\ge N_{16}(A)$, by \eqref{Eqn:Psi-direct-definition}, 
\eqref{Eqn:small-c-uniform-error}, \eqref{Eqn:large-c-uniform-error} and the triangle inequality, we obtain
\[
\begin{aligned}
\left|\sum_{k\in I}G_n(n-k)-\Psi_n(I)\right|
\le\sum_{c=1}^{n-2}|G_n(c)-h_n(c)|
\le\frac{30}{n^A}
\end{aligned}
\]
as desired. 
\end{proof}

\subsection{The case $M(I) \neq n-t_n$}

\begin{lemma}\label{Lem:factorial-threshold-weights}
For every integer $n\ge6$ and every integer $c$ with
$2\le c\le n-2$, we have $h_n(c)>0$. Moreover,
$\sum_{c=m}^{\infty}\frac{c-1}{c!}=\frac{1}{(m-1)!}$ for every integer $m\ge2$.
Finally, $q(c)>0$ for every $c\ge5$.
\end{lemma}

\begin{proof}
Set $R_n(c):=n(n-5)(c-1)-q(c)$, so that $h_n(c)=R_n(c)/c!$.
Since $R_n''(c)=12-6c\le0$ for $c\ge2$, $R_n$ is concave on
$[2,n-2]$, so its minimum is attained at one of the endpoints.
Substitution gives $R_n(2)=n(n-5)+1>0$ and
$R_n(n-2)=(n-6)(4n-5)+19\ge19>0$ for every $n\ge6$. Thus, $R_n(c) > 0$ for $2\le c\le n-2$, proving the first statement.

Next, summing the identity
$(c-1)/c!=1/(c-1)!-1/c!$ over $c\ge m$ gives
$\sum_{c=m}^{\infty}(c-1)/c!=1/(m-1)!$ for $m\ge2$. Finally,
$q(5)=14>0$ and
$q'(c)=3c^2-12c+8>0$ for $c\ge5$, so $q(c)>0$ throughout this range.
\end{proof}

\begin{theorem}\label{Thm:noncritical-factorial-threshold}
Let $t_n$ be defined by~\eqref{Eqn:tn-factorial-threshold}.
There exists a positive integer $N_{17}$, independent of the choice of $I$,
such that, for every $n\ge N_{17}$ and every set $I$ with 
$\{n-1\}\subsetneq I\subseteq\{2,3,\ldots,n-1\}$,
the following statements hold:
\begin{enumerate}[\rm(a)]
\item if $M(I)\ge n-t_n+1$, then $\lambda_{(n-1,1)}(\Supp_n(I))>\lambda_{(n-3,3)}(\Supp_n(I))$;
\item if $M(I)\le n-t_n-1$, then $\lambda_{(n-3,3)}(\Supp_n(I))>\lambda_{(n-1,1)}(\Supp_n(I))$.
\end{enumerate}
\end{theorem}

\begin{proof}
Choose $N_{17}\ge\max\{8,N_{16}(4)\}$. Then, for every $n\ge N_{17}$, Lemma~\ref{Lem:uniform-final-comparison} applies with $A=4$, and $30n^{-4}<4n^{-3}$ since $N_{17}\ge8$. Since $n!\ge n(n-1)>n(n-5)/2\ge(t_n-1)!$, the definition of $t_n$ gives $t_n\le n$. Set $m:=n-M(I)$. Then the term $h_n(m)$ occurs in
\eqref{Eqn:Psi-direct-definition}.
Since $h_n(1)=-2$, we may write
$\Psi_n(I)=-2+\sum_{k\in I\setminus\{n-1\}}h_n(n-k)$.

Suppose first that $m\le t_n-1$.
By Lemma~\ref{Lem:factorial-threshold-weights}, all terms $h_n(c)$
with $c\ge2$ that can occur in $\Psi_n(I)$ are positive. Consequently,
$\Psi_n(I)\ge-2+h_n(m)$.
Since $q(m)\le m^3$ for $m\ge2$,
\begin{equation}\label{Eqn:hn-noncritical-lower}
h_n(m)\ge n(n-5)\frac{m-1}{m!}-\frac{m^3}{m!}.
\end{equation}
For every integer $m\ge2$,
$(m-1)/m!=(1-1/m)/(m-1)!\ge1/(2(m-1)!)$. Also $2^3/2!=4$ and $3^3/3!=9/2$. For $m\ge3$, the successive
ratio of $m^3/m!$ is $(m+1)^2/m^3<1$. Hence
$m^3/m!\le9/2<5$ for every $m\ge2$.
Because $m\le t_n-1$, we have $(m-1)!\le(t_n-2)!$.
Using $n(n-5) \ge2(t_n-1)!$ from~\eqref{Eqn:tn-factorial-threshold},
we obtain that $n(n-5)(m-1)/m!\ge n(n-5)/(2(t_n-2)!)\ge t_n-1$.
Therefore, by~\eqref{Eqn:hn-noncritical-lower},
$h_n(m)\ge t_n-6$. Hence $\Psi_n(I)\ge-2+h_n(m)\ge t_n-8$.
Since $t_n\to\infty$, increase $N_{17}$ if necessary so that
$t_n\ge9$ for every $n\ge N_{17}$. Lemma~\ref{Lem:uniform-final-comparison} with $A=4$ then gives $(n(n-1)(n-5)/D_n)\bigl(\lambda_{(n-1,1)}(\Supp_n(I))-\lambda_{(n-3,3)}(\Supp_n(I))\bigr) \ge\Psi_n(I)-30n^{-4} \ge 1-30n^{-4}>0$.
Since $n\ge8$, it follows that
$\lambda_{(n-1,1)}(\Supp_n(I))>
\lambda_{(n-3,3)}(\Supp_n(I))$, proving part~(a).

Now suppose that $m\ge t_n+1$. Since $t_n\to\infty$, we may assume
$m\ge5$. Every $k\in I\setminus\{n-1\}$ satisfies
$n-k\ge m\ge5$.
By Lemma~\ref{Lem:factorial-threshold-weights}, $q(c)>0$ for $c\ge5$.
Therefore, for $m\le c\le n-2$, we have
$h_n(c)<n(n-5)\frac{c-1}{c!}$, and hence
\begin{equation}\label{Eqn:Psi-noncritical-upper}
\Psi_n(I)
\le -2+n(n-5)\sum_{c=m}^{\infty}\frac{c-1}{c!}
 = -2+\frac{n(n-5)}{(m-1)!}
\le -2+\frac{n(n-5)}{t_n!}<0,
\end{equation}
where the last inequality follows from~\eqref{Eqn:tn-factorial-threshold}.
Since $n(n-5)$ is even, both $n(n-5)/2$ and $t_n!$ are integers.
Thus $t_n!-n(n-5)/2\ge1$, and
$2-n(n-5)/t_n!=(2t_n!-n(n-5))/t_n!\ge2/t_n!$. On the other hand, $(t_n-1)!\le n(n-5)/2$ implies $t_n!\le t_n n(n-5)/2$.
Since $t_n\le n$ and $n(n-5) < n^2$, it follows that
$2/t_n! \ge 4/(t_n n(n-5)) > 4/n^3$.
Together with~\eqref{Eqn:Psi-noncritical-upper}, this gives
$\Psi_n(I)<-4/n^3$. Lemma~\ref{Lem:uniform-final-comparison}
with $A=4$ gives $(n(n-1)(n-5)/D_n)
\bigl(\lambda_{(n-1,1)}(\Supp_n(I))
-\lambda_{(n-3,3)}(\Supp_n(I))\bigr)
\le\Psi_n(I)+30n^{-4} 
<-\frac4{n^3}+30n^{-4}<0$. 
Therefore, $\lambda_{(n-3,3)}(\Supp_n(I))>\lambda_{(n-1,1)}(\Supp_n(I))$, as claimed in part (b).
\end{proof}

\subsection{The case $M(I) = n-t_n$}

We now compare the eigenvalues indexed by $(n-1,1)$ and $(n-3,3)$
for $I\in\mathcal F_n$.
We first derive an exact formula for their difference on
$\Supp_n(n-c)$, for $1\le c\le n-2$.

\begin{lemma}\label{Lem:critical-exact-weights}
For $1\le c\le n-2$, let $R_n(c)=n(n-5)(c-1)-q(c)$ and  
$w_n(c)=\lambda_{(n-1,1)}(\Supp_n(n-c))-
\lambda_{(n-3,3)}(\Supp_n(n-c))$.
Then
\begin{equation}\label{Eqn:critical-exact-weight}
w_n(c)
=
\frac{\binom{n}{c}}{n(n-1)(n-5)}
\left(
R_n(c)D_{n-c}
-
(-1)^{n-c}(n-c-1)(5c-2n-1)
\right).
\end{equation}
Moreover, there exists a positive integer $N_{18}$, independent of $c$,
such that, for every $n\ge N_{18}$ and every integer $c$ with
$t_n\le c\le n-2$, we have $w_n(c)>0$; in addition, for $t_n\le c\le n-3$, we have $w_n(c)>\sum_{d=c+1}^{n-2}w_n(d)$.
\end{lemma}

\begin{proof}
Choose $N_{18}$ large enough such that $t_n\ge26$ for every $n\ge N_{18}$.
Fix $n\ge N_{18}$. For $1\le c\le n-2$, write $k=n-c$.
Recall from the proof of Lemma~\ref{Lem:uniform-final-comparison} that
$a_i=D_i/i!=\sum_{\ell=0}^i(-1)^\ell/\ell!$ for $i\ge0$, with
$a_{-1}=0$. For every $k\ge2$, we have
\[
\begin{aligned}
k!a_{k-2}
&=D_k-k(-1)^{k-1}-(-1)^k
=D_k+(k-1)(-1)^k,\\
k!a_{k-3}
&=D_k-k(k-1)(-1)^{k-2}-k(-1)^{k-1}-(-1)^k\\
&=D_k-\bigl(k(k-1)-k+1\bigr)(-1)^k
=D_k-(k-1)^2(-1)^k.
\end{aligned}
\]
By~\eqref{Eqn:Gnc-def} and the relations
$a_n=D_n/n!$ and $\binom{n}{c}=n!/(c!k!)$, we have
\[
\begin{aligned}
\frac{n(n-1)(n-5)}{\binom{n}{c}}w_n(c)
&=k!\Bigl(\bigl(n(n-5)(c-1)-c(c-1)(c-5)\bigr)a_k
-3(c-1)a_{k-2}-2a_{k-3}\Bigr)\\
&=\bigl(n(n-5)(c-1)-c(c-1)(c-5)\bigr)D_k\\
&\quad -3(c-1)\bigl(D_k+(k-1)(-1)^k\bigr)
-2\bigl(D_k-(k-1)^2(-1)^k\bigr)\\
&=\bigl(n(n-5)(c-1)-q(c)\bigr)D_k
-(-1)^k(k-1)\bigl(3(c-1)-2(k-1)\bigr)\\
&=R_n(c)D_k-(-1)^k(k-1)(5c-2n-1),
\end{aligned}
\]
where we used~\eqref{Eqn:q-equivalent-forms} and the identity
$3(c-1)-2(k-1)=3c-2k-1=5c-2n-1$.
Replacing $k$ by $n-c$, this gives \eqref{Eqn:critical-exact-weight}
for every $1\le c\le n-2$.

Assume $t_n\le c\le n-2$. Since $n=k+c$, a direct expansion gives
\begin{equation}\label{Eqn:R-critical-expanded}
R_n(c)=2c^2k+ck^2-7ck-3c-k^2+5k+1.
\end{equation}
For $c\ge5$ and $k\ge2$,
\[
\begin{aligned}
2R_n(c)-ckn
&=
3c^2k+ck^2-14ck-6c-2k^2+10k+2\\
&=
ck(3c+k-14)-6c-2k^2+10k+2\\
&\ge
c\bigl(k(k+1)-6\bigr)-2k^2+10k+2\\
&\ge 3k^2+15k-28\\
&> 0.
\end{aligned}
\]
Hence $R_n(c)>\frac12ckn$.
Moreover,
\[
\begin{aligned}
|(k-1)(5c-2n-1)|
=(k-1)|3c-2k-1|
\le k(3c+2k+1)
\le4kn.
\end{aligned}
\]
Therefore, $\frac{|(k-1)(5c-2n-1)|}{R_n(c)D_k}\le\frac8c$.
Since $t_n\ge26$, we have $8/c\le1/2$ for $c\ge t_n$. Thus, for
$c\ge t_n$,
\begin{equation}\label{Eqn:critical-weight-comparison}
\frac12R_n(c)D_k
\le
R_n(c)D_k
-
(-1)^k(k-1)(5c-2n-1)
\le
\frac32R_n(c)D_k.
\end{equation}
This proves $w_n(c)>0$ for $t_n\le c\le n-2$.

For $c\ge t_n$ and $k=n-c\ge3$, applying \eqref{Eqn:R-critical-expanded} to 
$(c,k)$ and $(c+1,k-1)$ gives
\[
\begin{aligned}
2R_n(c)-R_n(c+1)
=
ck(2c-9)+k^2(c-2)+c(2c-7)+10k+4>0,
\end{aligned}
\]
and hence $R_n(c+1)<2R_n(c)$.
By Lemma~\ref{Lem:derangement-bounds}(a), $D_k\ge k-1$ for $k\ge3$.
Together with $D_k=kD_{k-1}+(-1)^k$, this gives
\[
\frac{kD_{k-1}}{D_k}
=1-\frac{(-1)^k}{D_k}
\le1+\frac{1}{k-1}
\le\frac32.
\]
Using
\eqref{Eqn:critical-weight-comparison},
$R_n(c+1)<2R_n(c)$, $kD_{k-1}/D_k\le3/2$, and
$\frac{\binom{n}{c+1}}{\binom{n}{c}}=\frac{k}{c+1}$, we obtain
\[
\begin{aligned}
\frac{w_n(c+1)}{w_n(c)}
&<
\frac{k}{c+1}
\cdot
3
\frac{R_n(c+1)}{R_n(c)}
\frac{D_{k-1}}{D_k}<
\frac9{c+1}.
\end{aligned}
\]
Since $t_n\ge26$, the preceding bound gives
$\frac{w_n(c+1)}{w_n(c)}<\frac13$ for $c\ge t_n$.
Consequently,
\[
\sum_{d=c+1}^{n-2}w_n(d)<w_n(c)\sum_{j\ge1}3^{-j}=\frac12w_n(c),
\]
which proves
$w_n(c)>\sum_{d=c+1}^{n-2}w_n(d)$ for $t_n\le c\le n-3$.
\end{proof}

Recall the definitions of $\mathcal{F}_n$ and $(\varepsilon_{t_n+1}(I),\ldots,\varepsilon_{n-2}(I))$ from \eqref{eq:calFn} and \eqref{eq:eps}, respectively. 

\begin{lemma}\label{Lem:critical-lexicographic}
Let $N_{18}$ be as in Lemma~\ref{Lem:critical-exact-weights}. For every $n\ge N_{18}$ and any $I,J\in\mathcal{F}_n$ with $I<_{\rm lex}J$, we have
$\lambda_{(n-1,1)}(\Supp_n(I))-\lambda_{(n-3,3)}(\Supp_n(I))
< \lambda_{(n-1,1)}(\Supp_n(J))-\lambda_{(n-3,3)}(\Supp_n(J))$.
\end{lemma}

\begin{proof}
With $w_n(c)$ as defined in Lemma~\ref{Lem:critical-exact-weights},
additivity gives
\[
\lambda_{(n-1,1)}(\Supp_n(I))
-\lambda_{(n-3,3)}(\Supp_n(I))
=
w_n(1)+w_n(t_n)
+
\sum_{c=t_n+1}^{n-2}\varepsilon_c(I)w_n(c).
\]
Let $i_0$ be the first coordinate at which $(\varepsilon_{t_n+1}(I),\ldots,\varepsilon_{n-2}(I))$ and $(\varepsilon_{t_n+1}(J),\ldots,\varepsilon_{n-2}(J))$ differ.
Then $\varepsilon_{i_0}(I)=0$ and $\varepsilon_{i_0}(J)=1$.
If $i_0\le n-3$, then Lemma~\ref{Lem:critical-exact-weights} gives
\[
\begin{aligned}
&\bigl(\lambda_{(n-1,1)}(\Supp_n(J))
-\lambda_{(n-3,3)}(\Supp_n(J))\bigr)
-
\bigl(\lambda_{(n-1,1)}(\Supp_n(I))
-\lambda_{(n-3,3)}(\Supp_n(I))\bigr)\\
&\ge w_n(i_0)
-\sum_{d=i_0+1}^{n-2}w_n(d)>0.
\end{aligned}
\]
If $i_0=n-2$, then by
Lemma~\ref{Lem:critical-exact-weights}, the difference on the left of this inequality is $w_n(n-2)>0$.
\end{proof}

\subsection{Proof of Theorem~\ref{Thm:main-aldous-threshold}}
\label{subsec:pfmain}

\begin{proof}[Proof of Theorem~\ref{Thm:main-aldous-threshold}]
Take $N_1$ to be a large enough integer such that the preceding results that require large enough $n$ and the eventual conditions below hold for every $n\ge N_1$ (in particular, $t_n > 3$). Fix $n \ge N_1$. Let $I$ be a set with $n-1\in I\subseteq\{2,3,\ldots,n-1\}$. 
By Theorem~\ref{Cor:aldous-two-candidate}, the (strictly) second largest eigenvalue $\Lambda(I)$ of $\mathrm{Cay}(S_n,\Supp_n(I))$ is only attained by one or both of $\rho_{(n-1,1)}$ and $\rho_{(n-3,3)}$. Hence it has the Aldous
property exactly when $\lambda_{(n-1,1)}(\Supp_n(I))\ge \lambda_{(n-3,3)}(\Supp_n(I))$.

If
$\lambda_{(n-3,3)}(\Supp_n(I))>
\lambda_{(n-1,1)}(\Supp_n(I))$,
then Theorem~\ref{Cor:aldous-two-candidate} gives that $\Lambda(I)$ is attained uniquely by $\rho_{(n-3,3)}$.
Similarly, if $\lambda_{(n-1,1)}(\Supp_n(I))>\lambda_{(n-3,3)}(\Supp_n(I))$,
then $\Lambda(I)$ is attained uniquely by $\rho_{(n-1,1)}$.

For $I=\{n-1\}$, equations~\eqref{Eqn:lambda-n-1-1}
and~\eqref{Eqn:lambda-n-3-3}, with $k=n-1$, give
\[
\lambda_{(n-3,3)}(\Supp_n(I))
=\frac{2(n-2)(n-3)}{n-5}D_{n-4} > 0 = \lambda_{(n-1,1)}(\Supp_n(I)).
\]
Thus, by the previous paragraph, $\Lambda(I)$ is attained uniquely by $\rho_{(n-3,3)}$. 

Henceforth, assume that $I\ne\{n-1\}$. Then
Theorem~\ref{Thm:noncritical-factorial-threshold} establishes
parts~{\rm (a)} and~{\rm (b)}.
It remains to consider $I\in\mathcal F_n$. Recall that the least and greatest elements of $\mathcal F_n$ under $<_{\rm lex}$ are $I_{\min}=\{n-t_n,n-1\}$ and
$I_{\max}=\{2,3,\ldots,n-t_n,n-1\}$, respectively.
We first determine the signs at these two extreme sets.

For $I_{\min}$, the definition of $\Psi_n$ and $h_n(1)=-2$ give
$\Psi_n(I_{\min})=-2+h_n(t_n)$.
Since $t_n!=t_n(t_n-1)!$,
\begin{equation}\label{Eqn:Psi-critical-min}
\Psi_n(I_{\min})
=
\frac{(t_n-1)(n(n-5)-2(t_n-1)!)-2(t_n-1)!-q(t_n)}{t_n!}.
\end{equation}
The numerator of this fraction is nonzero since it is congruent to $-q(t_n)\equiv-q(1)\equiv-2\pmod{(t_n-1)}$ and $t_n>3$.
Consequently, $|\Psi_n(I_{\min})|\ge1/t_n!$. Moreover, since 
$t_n!\le t_n n(n-5)/2<n^3/2$, we have $|\Psi_n(I_{\min})|>2/n^3$.
Lemma~\ref{Lem:uniform-final-comparison} with $A=4$ gives an error at
most $30n^{-4}$ for sufficiently large $n$. Since $30n^{-4}<2/n^3$
for $n\ge16$, it therefore gives
\begin{equation}\label{Eqn:critical-min-sign}
\begin{aligned}
&\quad \, \operatorname{sgn}\bigl(
\lambda_{(n-1,1)}(\Supp_n(I_{\min}))
-\lambda_{(n-3,3)}(\Supp_n(I_{\min}))\bigr)\\
&=
\operatorname{sgn}\bigl((t_n-1)(n(n-5)-2(t_n-1)!)
-2(t_n-1)!-q(t_n)\bigr).
\end{aligned}
\end{equation}

For $I_{\max}$, using $h_n(1)=-2$ and substituting $c=n-k$, we have
$\Psi_n(I_{\max})=-2+\sum_{c=t_n}^{n-2}h_n(c)$.
For $c\ge3$, the identity
$q(c)=c(c-1)(c-2)-3c(c-1)+3c-1$ gives
\[
\frac{q(c)}{c!}=\frac{c(c-1)(c-2)-3c(c-1)+3c-1}{c!}
=\frac1{(c-3)!}-\frac3{(c-2)!}+\frac3{(c-1)!}-\frac1{c!}.
\]
Thus, for $m\ge3$,  
\[
\begin{aligned}
\sum_{c=m}^{\infty}\frac{q(c)}{c!}
&=\sum_{j=m-3}^{\infty}\frac1{j!}
-3\sum_{j=m-2}^{\infty}\frac1{j!}+3\sum_{j=m-1}^{\infty}\frac1{j!}
-\sum_{j=m}^{\infty}\frac1{j!}\\
&=\frac1{(m-3)!}-\frac2{(m-2)!}+\frac1{(m-1)!}\\
&=\frac{(m-1)(m-2)-2(m-1)+1}{(m-1)!}\\
&=\frac{m^2-5m+5}{(m-1)!}.
\end{aligned}
\]
This together with Lemma~\ref{Lem:factorial-threshold-weights} gives, for
$3\le m\le n-2$,
\[
\begin{aligned}
\sum_{c=m}^{n-2}\frac{c-1}{c!}
&=
\sum_{c=m}^{\infty}\frac{c-1}{c!}-\sum_{c=n-1}^{\infty}\frac{c-1}{c!}
=
\frac1{(m-1)!}-\frac1{(n-2)!},\\
\sum_{c=m}^{n-2}\frac{q(c)}{c!}
&=
\sum_{c=m}^{\infty}\frac{q(c)}{c!}-\sum_{c=n-1}^{\infty}\frac{q(c)}{c!}
=
\frac{m^2-5m+5}{(m-1)!}
-\frac{n^2-7n+11}{(n-2)!}.
\end{aligned}
\]
Applying these identities to $m=t_n$ and using the definition of $\Psi_n$ (see \eqref{Eqn:Psi-direct-definition}), we obtain  
\begin{equation}\label{Eqn:Psi-critical-max}
\begin{aligned}
\Psi_n(I_{\max}) &= h_n(1) + \sum_{c=t_n}^{n-2} h_{n}(c) \\
&=-2+n(n-5)\sum_{c=t_n}^{n-2}\frac{c-1}{c!} - \sum_{c=t_n}^{n-2}\frac{q(c)}{c!} \\
&=-2+\frac{n(n-5)-(t_n^2-5t_n+5)}{(t_n-1)!}
+\frac{n^2-7n+11-n(n-5)}{(n-2)!}\\
&=
\frac{n(n-5)-2(t_n-1)!-(t_n^2-5t_n+5)}{(t_n-1)!}
-\frac{2n-11}{(n-2)!}.
\end{aligned}
\end{equation}

Since
\[
\frac{2(t_n-1)!+q(t_n)}{t_n-1}-(t_n^2-5t_n+5)
=\frac{2((t_n-1)!-t_n+2)}{t_n-1}>0
\]
for $t_n\ge2$, parts~{\rm (c)(i)--(iii)} cover all possibilities
for $n(n-5)-2(t_n-1)!$. Suppose first that
$n(n-5)-2(t_n-1)!\le t_n^2-5t_n+5$.
Since the left-hand side is even whereas the right-hand side is odd,
we have $n(n-5)-2(t_n-1)!\le t_n^2-5t_n+4$.
Thus~\eqref{Eqn:Psi-critical-max} gives
$\Psi_n(I_{\max})\le-\frac{1}{(t_n-1)!}$. Since
$(t_n-1)!\le n(n-5)/2<n^2/2$, we have $\Psi_n(I_{\max})<-2/n^2$.
Lemma~\ref{Lem:uniform-final-comparison} with $A=4$ gives an error at
most $30n^{-4}$ for sufficiently large $n$. Since $30n^{-4}<2/n^2$
for $n\ge4$, this shows that
$\lambda_{(n-1,1)}(\Supp_n(I_{\max}))
<\lambda_{(n-3,3)}(\Supp_n(I_{\max}))$
for sufficiently large $n$. This and Lemma~\ref{Lem:critical-lexicographic} imply that the same strict inequality holds for every $I\in\mathcal F_n$. So, by the uniqueness argument (the second paragraph in this proof), $\Lambda(I)$ is attained uniquely by $\rho_{(n-3,3)}$, establishing part~{\rm (c)(i)}.

Next suppose that $n(n-5)-2(t_n-1)!\ge \frac{2(t_n-1)!+q(t_n)}{t_n-1}$.
If the equality held, then the numerator in~\eqref{Eqn:Psi-critical-min}
would be zero, but this cannot happen as shown above because this numerator is congruent to $-2$ modulo $t_n-1$. Thus the assumed inequality is strict.
Hence~\eqref{Eqn:critical-min-sign} gives
$\lambda_{(n-1,1)}(\Supp_n(I_{\min}))
>\lambda_{(n-3,3)}(\Supp_n(I_{\min}))$.
This and Lemma~\ref{Lem:critical-lexicographic} imply that the same strict inequality holds for every $I\in\mathcal F_n$, so $\Lambda(I)$ is attained uniquely by $\rho_{(n-1,1)}$, proving
part~{\rm (c)(ii)}.

Finally, suppose that $t_n^2-5t_n+5<n(n-5)-2(t_n-1)!
<\frac{2(t_n-1)!+q(t_n)}{t_n-1}$. The
second inequality and~\eqref{Eqn:critical-min-sign} give
$\lambda_{(n-1,1)}(\Supp_n(I_{\min}))
<\lambda_{(n-3,3)}(\Supp_n(I_{\min}))$. By \eqref{Eqn:Psi-critical-max}, the first inequality implies, for sufficiently large $n$,
\[
\Psi_n(I_{\max})
\ge\frac1{(t_n-1)!}-\frac{2n-11}{(n-2)!} \geq \frac{2}{n(n-5)}-\frac{2n-11}{(n-2)!} > \frac{2}{n^2}-\frac{1}{n^2}
=\frac1{n^2}.
\]
Lemma~\ref{Lem:uniform-final-comparison} with $A=4$ gives an error at
most $30n^{-4}$ for sufficiently large $n$. Since $30n^{-4}<1/n^2$
for $n\ge6$, it follows that $\lambda_{(n-1,1)}(\Supp_n(I_{\max}))
>\lambda_{(n-3,3)}(\Supp_n(I_{\max}))$. By Lemma~\ref{Lem:critical-lexicographic}, $\lambda_{(n-1,1)}(\Supp_n(I))-
\lambda_{(n-3,3)}(\Supp_n(I))$ is strictly increasing along the lexicographic order $<_{\rm lex}$, beginning with a negative value at $I = I_{\min}$ and finishing with a positive value at $I = I_{\max}$. Therefore, there is at most one set $I$ at which the two eigenvalues are equal, establishing part~{\rm (c)(iii)}.

This completes the proof of Theorem~\ref{Thm:main-aldous-threshold}.
\end{proof}

\section{Concluding remarks and open problems}\label{Sec:conclusion}

Combining Theorem~\ref{Thm:main-aldous-threshold} with
the results of Li, Xia and Zhou~\cite[Theorem~1.3]{LXZ2023EJC}
and Lv and Zhou~\cite{LZ2026ARXIV},
we obtain the following partial classification.
There exists a positive integer $N$, independent of $I$,
such that, for every $n\ge N$ and every nonempty set
$I\subseteq\{2,3,\ldots,n\}$ with $\{n-1,n\}\nsubseteq I$, the following hold:
\begin{enumerate}[\rm(a)]
\item if $I\subseteq\{2,3,\ldots,n-2\}$, then the strictly
second largest eigenvalue of
$\mathrm{Cay}(S_n,\Supp_n(I))$ is attained by
$\rho_{(n-1,1)}$;

\item if $n\in I\subseteq\{2,3,\ldots,n-2,n\}$, then the strictly second largest eigenvalue of $\mathrm{Cay}(S_n,\Supp_n(I))$ is attained uniquely by $\rho_{(n-2,2)}$;

\item if $n-1\in I\subseteq\{2,3,\ldots,n-1\}$, then the (strictly) second largest
eigenvalue of $\mathrm{Cay}(S_n,\Supp_n(I))$ is attained by one or
both of $\rho_{(n-1,1)}$ and $\rho_{(n-3,3)}$. 
\end{enumerate}

In case (c), Theorem~\ref{Thm:main-aldous-threshold} determines the irreducible representation attaining the second largest eigenvalue in all situations except when $I\in\mathcal F_n$ and $t_n^2-5t_n+5<n(n-5)-2(t_n-1)!<(2(t_n-1)!+q(t_n))/(t_n-1)$. In this exceptional case the difference $\lambda_{(n-1,1)}(\Supp_n(I))-\lambda_{(n-3,3)}(\Supp_n(I))$ is strictly increasing along the lexicographic order $<_{\rm lex}$ from a negative value to a positive value. 

For $\{n-1,n\}\subseteq I\subsetneq\{2,3,\ldots,n\}$,
Li, Xia and Zhou~\cite[Theorem~1.3]{LXZ2023EJC} showed that
$\mathrm{Cay}(S_n,\Supp_n(I))$ does not have the Aldous property
for $n\ge5$. (The excluded case $I=\{2,3,\ldots,n\}$ gives the
complete graph.) Nevertheless, determining the irreducible
representation(s) that attain the strictly second largest eigenvalue
remains unresolved in general and appears substantially more
complicated. Our results suggest that the strictly second largest
eigenvalue may not always be attained by a representation from any
fixed finite collection of candidate partitions. Thus, a general
classification may require characterizing the partitions indexing the irreducible representations attaining this eigenvalue
directly in terms of $I$.

\begin{problem}
For sufficiently large $n$ and every $I$ with $\{n-1,n\}\subseteq I\subseteq\{2,3,\ldots,n\}$, characterize, in terms of $n$ and $I$, the irreducible representation(s) of $S_n$ that attain the strictly second largest eigenvalue of $\mathrm{Cay}(S_n,\Supp_n(I))$. 
\end{problem}

As mentioned above, in part (c)(iii) of Theorem~\ref{Thm:main-aldous-threshold},
the difference in that part changes from negative to positive along the
lexicographic order $<_{\rm lex}$. However, this theorem does not specify explicitly where this transition occurs. This leads to the following problem.

\begin{problem}
For sufficiently large $n$ with $t_n^2-5t_n+5<n(n-5)-2(t_n-1)!<(2(t_n-1)!+q(t_n))/(t_n-1)$, determine the unique transition in the lexicographic order $<_{\rm lex}$ on $\mathcal F_n$ when the second largest eigenvalue of $\mathrm{Cay}(S_n,\Supp_n(I))$ changes from $\lambda_{(n-3,3)}(\Supp_n(I))$ to $\lambda_{(n-1,1)}(\Supp_n(I))$, including any set $I$ at which the two eigenvalues are equal.
\end{problem}

\medskip
\noindent\textbf{Statement on the use of AI.}
Under the guidance of the authors, ChatGPT (GPT-5.6 Sol) was used to 
assist with the formulation
and proof of Lemma~\ref{Lem:level-support-average}, to help simplify computations in Sections~\ref{Sec:intermediate-support}--\ref{Sec:remaining-partitions},
and to generate the initial draft of Section~\ref{Sec:final-comparison},
including its mathematical arguments, proofs, and computations.
Google Gemini (Gemini 3.1 Pro) was used solely to suggest the
approach to the cases of support sizes 2 and 3 in
Subsection~\ref{Sec:support-2-3}.
All other mathematical statements, proofs, and arguments
were developed by the authors.

From August to October 2026, the authors used the web
versions of ChatGPT (\url{https://chatgpt.com}) and
Google Gemini (\url{https://gemini.google.com}).
The materials supplied to these tools consisted of
mathematical questions, calculations, and manuscript
drafts prepared by the authors. The authors confirm
that they were authorised to provide these materials
to the AI tools.

All AI-assisted mathematical arguments, proofs, and
computations were carefully verified by the authors,
who also reviewed and revised the corresponding text.
The authors take full responsibility for the correctness
and content of the manuscript.

\medskip
\noindent\textbf{Acknowledgements.}
Chenhui Lv was supported by the Outstanding Doctoral Students Overseas
Study Program of University of Science and Technology of China.
This work was completed during Chenhui Lv's visit to The University of
Melbourne, whose support and hospitality he gratefully acknowledges.
Sanming Zhou was supported by Discovery Project DP250104965 of the
Australian Research Council.

\end{document}